\documentclass[11pt]{article}

\usepackage[utf8]{inputenc}
\usepackage[T1]{fontenc}
\usepackage{lmodern}
\usepackage[english]{babel}
\usepackage{amsmath}
\usepackage{amssymb}
\usepackage{amsthm}
\usepackage{mathtools}
\usepackage[a4paper,margin=1in]{geometry}
\usepackage{hyperref}

\newtheorem{proposition}{Proposition}[section]
\newtheorem{definition}{Definition}[section]
\newtheorem{theorem}{Theorem}[section]

\newtheorem{corollary}{Corollary}[section]

\mathtoolsset{showonlyrefs}
\numberwithin{equation}{section}
\newcommand{\dd}{\mathop{}\!\mathrm{d}}
\newcommand{\Lp}[2]{L^{#1}(#2)}
\newcommand{\C}[1]{C([0,T];#1)}
\newcommand{\Wpk}[3]{W^{#1,#2}(#3)}
\newcommand{\Aoperator}{A(\cdot)}
\newcommand{\evolfamily}{\{E(t,s)\}_{0 \leq s \leq t \leq T}}
\newcommand{\dualpair}[2]{\langle #1, #2 \rangle_{X \times X^*}}
\newcommand{\sn}[1]{\Sigma_n (#1) }
\newcommand{\snql}{\sn{q,\lambda}}
\newcommand{\p}[1]{(p_#1)}

\title{Mild Solutions for Non-Autonomous Evolution Equations with Nonlocal Initial Conditions and Superlinear Nonlinearities}
\author{
Irene Benedetti\thanks{Department of Mathematics and Computer Science, University of Perugia, Perugia, Italy. \texttt{irene.benedetti@unipg.it}} 
\and
Vittorio Colao\thanks{Department of Mathematics and Computer Science, University of Calabria, Rende (CS), Italy. \texttt{vittorio.colao@unical.it}}
}
\date{}
\begin{document}
\maketitle
\begin{abstract}
\noindent We investigate the existence of mild solutions for a class of non-autonomous evolution equations driven by non-autonomous $m$-dissipative operators and subject to nonlocal initial conditions. The nonlinear term is allowed to exhibit superlinear growth and is assumed to satisfy a suitable dissipative condition on annular regions of the state space. By combining maximal $p$-regularity techniques with the Leray–Schauder continuation principle, we obtain global existence results without imposing Lipschitz continuity or compactness assumptions on either the nonlinear term or the nonlocal initial condition. Several applications involving nonlinear parabolic problems with nonlocal initial data are provided to illustrate the scope and effectiveness of the proposed theoretical framework.
\end{abstract}

\noindent {\bf Keywords:} Evolution equation, $m$-dissipative operator, Fixed point, Evolution System.

\vspace{.2cm}
\noindent {\bf Mathematics Subject Classification (2020):} 34G20, 34B10, 35A01, 35A16.

\section{Introduction}

Nonlocal initial conditions have become an important subject of study in the theory of evolution equations, 
motivated by their ability to model phenomena with memory effects, cumulative influences or spatially global constraints. Indeed in classical initial value problems, an initial state is explicitly prescribed while in nonlocal formulations, the initial datum is given through an implicit condition of the type
\[
u(0) = g(u),
\]
where \(g\) is an operator representing a functional dependence, e.g. on the history or spatial profile of $u$. 
This formulation is broad enough to include, as special cases, classical multi-point initial specifications, 
integral (average) conditions, and periodicity requirements. 
For instance, a multi-point condition can be written as 
\begin{equation}\label{eq:multipoint}
u(0,x) + g\big(t_1,\dots,t_m; u(\cdot,x)\big) = u_0(x),
\end{equation}
with $0 < t_1 < \cdots < t_m \le T$, 
extending the standard Cauchy initial condition by incorporating the solution’s values at intermediate times $t_1, \dots, t_m$,
as in the seminal work  \cite{Byszewski1991}.
Since the above cited paper by Byszewski, a variety of existence results have been obtained over the years by different methods and under diverse hypotheses. 
Among the researchers who have contributed to the development of the theory of nonlocal Cauchy problems, we mention Paicu and Vrabie~\cite{PaicuVrabie2010}, who studied an abstract semilinear equation with an initial condition of type~\eqref{eq:multipoint}. We also refer to Ntouyas and collaborators~\cite{Ntouyas2005} for a survey of various existence techniques. For more recent advances on nonlocal problems, see~\cite{BezerraSastreSilva2024,ColaoMuglia2022,LinTyniZimmermann2024,SchmitzWalker2024,XuCaraballoValero2024,XuColaoMuglia2021}.
Regarding the nonlinear term, in most of the existing results in the literature, it is assumed to exhibit
sublinear growth. Even when this assumption is not required at the abstract level, the
Vainberg theorem (see Theorem \ref{thm:caratheodory} in Section \ref{preliminaries}) typically forces one to impose such a
condition on the forcing term in applications to partial differential equations in order
to ensure the required regularity of the associated Nemytskĭı operator. By exploiting the
regularizing properties of semigroups generated by autonomous elliptic operators, this
restriction was overcome in \cite{BenedettiCiani2022}, \cite{BenedettiFennourPalazzoni2025} and \cite{BenedettiRocha2019} through the implementation of a
suitable approximation technique. As a result, the authors established the existence of
mild solutions for autonomous problems in the presence of superlinear nonlinearities.
Nevertheless, most existing contributions are limited to autonomous or mildly nonautonomous settings, often assuming global Lipschitz continuity of the nonlinearity to apply standard fixed point arguments or relying on regularity assumptions.
This is a significant limitation, as many real-world phenomena exhibit nonautonomous behavior, 
where the system's dynamics depend on time in a more complex manner.
Moreover, the non-autonomous nature of the problem often results in the loss of key properties and cannot be regarded as a straightforward extension of the autonomous case.

In recent years, the theory of maximal \( p \)-regularity has emerged as a powerful tool for the analysis of nonautonomous evolution equations; see \cite{Achache2018,ArendtChillFornaro2007,LaasriMugnolo19}.

\noindent In our approach, maximal \(p\)-regularity is not used merely as a well-posedness device, but rather as a tool to derive an energy-type estimate for mild solutions in the Banach space setting. More precisely, maximal \(p\)-regularity allows us to justify an inequality of the form
\[
\|u(t)\|_X^2-\|u(s)\|_X^2 \le 2\int_s^t \langle f(r),j_X(u(r))\rangle\,\dd r,
\]
where \(j_X\) denotes the duality map of the uniformly smooth space \(X\).
This estimate plays a central role in the paper: it provides the a priori bounds needed to control possible fixed points along the Leray--Schauder Theorem and, combined with compactness of the evolution family, it yields the boundedness and non-transversality properties required by the continuation principle. In particular, the energy inequality is the key tool that allows us to treat superlinear Carath\'eodory nonlinearities under dissipativity assumptions imposed only on suitable annular regions.

In synthesis, in this article, we extend the above cited methodologies to a broader class of nonautonomous evolution equations 
with  nonlocal initial conditions. Namely, we give sufficient conditions for the existence of at least one mild solution of the following class of abstract nonlinear differential equations
\begin{equation}
    \label{main-prob}
\begin{cases}
u'(t) = A(t)u(t) + f(t,u(t)), \quad \text{a.e. } t \in [0,T],\\
u(0)=g(u).
\end{cases}
\end{equation}
We focus on problems where the linear part is governed by a time-dependent family of $m$-dissipative operators generating a compact evolution family. 
Adapting the approximation scheme used in \cite{BenedettiCiani2022,BenedettiFennourPalazzoni2025,BenedettiRocha2019} we are able to consider nonlinear terms with superlinear growth only satisfying dissipativity conditions on suitable annular regions, rather than global coercivity.

By  constructing suitable approximations and exploiting compactness properties, we establish the existence of mild solutions without imposing Lipschitz continuity, replacing it with the much weaker and more natural assumption that the nonlinearity is of Carath\'eodory type.

Finally, we complete our results by providing several applications to parabolic-type differential problems with integral, multipoint, or periodic initial conditions, allowing for reaction terms exhibiting superlinear growth of logistic or Nagumo type. In particular, in Section~\ref{evolution-operator} we present two illustrative examples of operators satisfying the assumptions required in our analysis, namely a time-dependent generalization of the classical Laplacian and of the fractional Laplacian. In Section~\ref{Ex}, we then discuss several parabolic problems associated with these operators, considering the usual Dirichlet boundary conditions for the classical Laplacian and Wentzell boundary conditions for the fractional Laplacian, as introduced in~\cite{CreoLancia2024}. In the cited paper, besides establishing the $p$-maximality properties of the self-adjoint operator associated with the regional fractional Laplacian and the ultracontractivity of the corresponding evolution system, the authors also prove the existence and uniqueness of a mild solution to a semilinear parabolic equation involving the regional fractional Laplacian with dynamic boundary conditions, under the assumption that the nonlinear term is locally Lipschitz continuous. Building upon those results, in the present paper we prove the existence of solutions for semilinear parabolic problems by considering the same generalization of the fractional Laplacian, while allowing for more general nonlinear terms and nonlocal initial conditions. In particular, we can associate to these problems nonlocal initial conditions of the type described in Section \ref{nonlocal-condition} (see example \eqref{creolancia1}) and we are able to treat nonlinearities that are not locally Lipschitz (see example \eqref{creolancia2}), which represents a main novelty of our approach. On the other hand, our analysis is restricted to domains with a more regular boundary than those considered in \cite{CreoLancia2024}, and, as a consequence of dropping the local Lipschitz continuity assumption on the nonlinear term, uniqueness of solutions is no longer guaranteed. 

\section{Preliminaries}\label{preliminaries}

In this section, we collect some fundamental results and tools that will be used throughout the paper. 

\noindent Let $\Omega$ be a measurable subset of $\mathbb{R}^d$, $d \geq 1$. For $p \ge 1$,
we denote by $L^p(\Omega)$ the classical Lebesgue space of all (equivalence classes of) measurable functions with values in $\mathbb{R}$, whose absolute value raised to the power $p$ is integrable over $\Omega$; by $H^1_0(\Omega)$ we denote the usual Sobolev space obtained as the closure of the space of smooth functions with compact support in $\Omega$ with respect to the $H^1$-norm; for $0 < s < 1$, we denote by $H^s(\Omega)$ the fractional Sobolev space of order $s$, endowed
with the norm
\[
\|u\|_{H^s(\Omega)}^2
= \|u\|_{L^2(\Omega)}^2
+ \int_\Omega \int_\Omega \frac{|u(x)-u(y)|^2}{|x-y|^{d+2s}}
\, dx\, dy;
\]
given a Banach space $X$ and an interval $[0,T] \subset \mathbb{R}$, $\Lp{p}{0,T;X}$ consists of all strongly measurable functions from the interval $[0,T]$ into $X$ whose norm in $X$ is $p$-integrable over $(0,T)$; by $W^{1,p}(0,T;X)$ we denote the Sobolev space of all functions $u \in L^p(0,T;X)$ whose weak time derivative $u'$ belongs to $L^p(0,T;X)$; by $C([0,T];X)$ or $C^\infty([0,T];X)$ we denote the spaces of continuous or of class $C^\infty$ maps from $[0,T]$ into $X$.

\noindent The following theorem characterizes when a Carathéodory nonlinearity induces a well-defined and continuous Nemytskĭı operator between Lebesgue spaces. This result is crucial for treating superlinear nonlinearities in our framework.

\begin{theorem}[Theorem~19.1 in \cite{Vain}]\label{thm:caratheodory}
    Let $B$ be a measurable set in an $s$-dimensional Euclidean space and let $h: B \times \mathbb{R} \to \mathbb{R}$ be a Carathéodory function, i.e., continuous with respect to $u \in \mathbb{R}$ for almost every $x \in B$ and measurable with respect to $x \in B$ for every $u \in \mathbb{R}$. Then the Nemytskĭı operator associated to $h$, defined by $H(u)(x) = h(x, u(x))$, is a continuous and bounded operator from $L^p(B)$ into $L^q(B)$, for $p, q \in [1,+\infty)$, if and only if there exist a function $a \in L^q(B)$ and a constant $b \geq 0$ such that, for every $v \in \mathbb{R}$,
    \[
    |h(x, v)| \leq a(x) + b|v|^{p/q}.
    \]
    \end{theorem}
    \noindent A key ingredient in our approach is the Leray--Schauder continuation principle, a powerful fixed point theorem for compact operators in Banach spaces (see \cite{LeraySchauder1934}; see also \cite{ColaoMuglia2022}). We state it here for convenience:

    \begin{theorem}[Leray–Schauder continuation principle]\label{thm:L-S}
    Let $Q$ be a closed convex subset of a Banach space $B$ and let $\Sigma: Q \times [0, 1] \to B$ be a continuous map sending bounded subsets of $Q \times [0, 1]$ into relatively compact subsets of $B$. Assume that:
    \begin{itemize}
        \item[(a)] $\Sigma(x, 0) = x_0 \in \operatorname{int}(Q)$ for all $x \in Q$.
        \item[(b)] The fixed point set
        \[
        F = \{x \in Q \mid x = \Sigma(x, \lambda) \text{ for some } \lambda \in [0, 1] \}
        \]
        is bounded and does not meet the boundary $\partial Q$ of $Q$.
    \end{itemize}
    Then the map $x \mapsto \Sigma(x, 1)$ has a fixed point in $Q$.
    \end{theorem}
    \noindent Before proceeding, we recall the concept of uniformly smooth Banach spaces and the duality mapping. With these notions we will then formulate inequality \eqref{eq:energy-inequality}, which will play a central role 
    in the proof of our main result.
    \begin{definition}
    A Banach space \((X, \|\cdot\|_X)\) is called \emph{uniformly smooth} if the following limit 
    \[
    \lim_{\lambda \to 0} \frac{\|x + \lambda h\|_X - \|x\|_X}{\lambda} = D\|x\|(h)
    \]
    exists uniformly, for every \(x, h \in B_X\), where $B_X$ denotes the unit sphere in $X$ and \(D\|x\|\) the G\^ateaux derivative of the norm at \(x\). 
    \end{definition}
    \begin{definition}
    The \emph{duality mapping} \(j_X \colon X \to 2^{X^*}\) is defined by
    \[
    j_X(x) := \left\{ \varphi \in X^* \ \Big| \ \dualpair{x}{\varphi} = \|x\|_X^2 \ \text{ and } \ \|\varphi\|_{X^*} = \|x\|_X \right\}.
    \]
    \end{definition}
    When $1 < p < \infty$, $L^p$-spaces are uniformly smooth.
    \begin{proposition}\label{prop:dualitysmooth}
    If \(X\) is uniformly smooth, then \(j_X\) is single-valued, i.e., \(j_X \colon X \to X^*\), and satisfies:
    \begin{enumerate}
        \item \emph{Homogeneity}: \(j_X(\alpha x) = \alpha j_X(x)\) for all \(\alpha \geq 0\);
        \item \emph{Monotonicity}: \(\dualpair{x - y}{j_X(x) - j_X(y)} \geq 0\) for all \(x, y \in X\);
        \item \emph{Continuity}: \(j_X\) is norm-to-norm continuous.
    \end{enumerate}
    \end{proposition}

    \noindent In the case of linear evolution equations in Hilbert spaces, the classical energy inequality of Lions and Magenes provides a powerful tool for obtaining a priori estimates on solutions. 
However, when working in general Banach spaces, and in particular in \( L^p \) spaces with \( p \neq 2 \), such a result is not directly applicable and it is false in the general setting. 
Nevertheless, if the family of operators admits maximal regularity, it is still possible to obtain a fundamental energy estimate for mild solutions, as stated in the following proposition.

\noindent For the reader's convenience, in order to better understand the result stated in the proposition, we recall the definition of $m$-dissipative operators and of maximal $p$-regularity in the framework of uniformly smooth Banach spaces.
\begin{definition}
A linear operator $A:D(A)\subset X \to X$ is said to be dissipative if for every $x \in D(A)$ the following inequality holds
\[
\dualpair{Ax}{j_X(x)} \leq 0
\]
and it is said to be $m$-dissipative if the operator $\lambda I - A$ is surjective for every $\lambda > 0$.
\end{definition}
\begin{definition}\label{def:maximal-p-regularity}
Let \(X\) be a Banach space, \(D\subset X\) a Banach subspace (with its graph norm) and let \(\Aoperator:[0,T]\to\mathcal L(D,X)\) be a family of (possibly unbounded) operators with common domain \(D\). We say that \(\Aoperator\) has maximal \(p\)-regularity on \([0,T]\) (for some \(p\in[1,\infty)\)) if for every \(f\in \Lp{p}{0,T;X}\) and every \(u_0\in D\) the nonhomogeneous Cauchy problem
\[
\begin{cases}
u'(t)=A(t)u(t)+f(t),\quad\text{a.e. }t\in(0,T),\\
u(0)=u_0,
\end{cases}
\]
admits a unique strong solution \(u\in \Wpk{1}{p}{0,T;X}\cap \Lp{p}{0,T;D}\).
\end{definition}

\begin{proposition}\label{prop:energy}
Let \( X \) be a uniformly smooth Banach space. Consider a family \( \Aoperator \colon [0,T] \to \mathcal{L}(D, X) \) of closed, densely defined \( m \)-dissipative operators with common domain \( D \subset X \). Assume \( \Aoperator \) has maximal \( p \)-regularity on \([0,T]\).

Let \( \evolfamily \subset \mathcal{L}(X) \) be the evolution family associated to \( \Aoperator \). Then for any \( f \in \Lp{1}{0,T;X} \) and \( u_0 \in X \), the mild solution
\[
u(t) := E(t,0)u_0 + \int_0^t E(t,s)f(s) \dd s
\]
satisfies for all \( 0 \leq s \leq t \leq T \):
\begin{equation}\label{eq:energy-inequality}
\|u(t)\|_X^2 - \|u(s)\|_X^2 \leq 2 \int_s^t \langle f(r), j_X(u(r)) \rangle_{X \times X^*} \dd r.
\end{equation}
\end{proposition}

\begin{proof}[Proof]
First, we extend \( f \in \Lp{1}{0,T;X} \) to \( \tilde{f} \in \Lp{1}{\mathbb{R};X} \) by zero outside \([0,T]\). Let \( \rho \in C_c^\infty(\mathbb{R}) \) be a mollifier satisfying:
\begin{itemize}
    \item \( \rho \geq 0 \), \( \text{supp}(\rho) \subset [-1,1] \)
    \item \( \int_{\mathbb{R}} \rho(t) \dd t = 1 \)
\end{itemize}
and define the scaled mollifiers \( \rho_n(t) := n\rho(nt) \) for \( n \in \mathbb{N} \). The regularized approximations:
\[
f_n := \rho_n * \tilde{f} 
\]
satisfy \( f_n \in C^\infty(\mathbb{R};X) \cap \Lp{1}{\mathbb{R};X} \) and converge to \( \tilde{f} \) in \( \Lp{1}{\mathbb{R};X} \) by standard mollification properties \cite{HvNVW16}, and restricting to \((0,T)\), we get \( f_n \to f \) in \( \Lp{1}{0,T;X} \), and $ \{ f_n\} \subset \Lp{p}{0,T;X}$ for any $p\in  [1,+\infty]$.

\noindent Since \( D \) is dense in \( X \), select \( \{u_{0,n}\} \subset D \) with \( u_{0,n} \to u_0 \) in \( X \). For each \( n \), the maximal regularity assumption yields unique solutions:
\[
v_n \in \Lp{p}{0,T;D} \cap \Wpk{1}{p}{0,T;X}
\]
satisfying:
\[
\begin{cases}
    v_n'(t) = A(t)v_n(t) + f_n(t), & \text{a.e. } t \in [0,T], \\
    v_n(0) = u_{0,n}.
\end{cases}
\]

\noindent From \cite[Lemma 1.3]{Kato67}, the energy identity for dissipative systems becomes:
\[
\frac{\dd}{\dd t}\|v_n(t)\|_X^2 = 2\langle v_n'(t), j_X(v_n(t))\rangle = 2\langle f_n(t) + A(t)v_n(t), j_X(v_n(t))\rangle.
\]
Using \( m \)-dissipativity (\( \langle A(t)v_n(t), j_X(v_n(t))\rangle \leq 0 \) for every $t \in [0,T]$) we get
\[
\frac{\dd}{\dd t}\|v_n(t)\|_X^2 \leq 2\langle f_n(t), j_X(v_n(t))\rangle \quad \text{a.e.}
\]
Integrating over \([s,t]\):
\begin{equation}\label{eq:energy}
\|v_n(t)\|_X^2 - \|v_n(s)\|_X^2 \leq 2\int_s^t \langle f_n(r), j_X(v_n(r))\rangle \dd r.
\end{equation}

\noindent Using the integral formulas,
\[
v_n(t) = E(t,0)u_{0,n} + \int_0^t E(t,r)f_n(r) \dd r,
\]
\[
u(t) = E(t,0)u_0 + \int_0^t E(t,r)f(r) \dd r
\]
we estimate $\| v_n(t) - u(t)\|_X.$
Indeed, by the Lumer-Phillips Theorem (see Theorem 3.4.2 in \cite{V2}), \( m \)-dissipativity implies \( \|E(t,s)\|_{\mathcal{L}(X)} \leq 1 \). Thus:
\[
\|v_n(t) - u(t)\|_X \leq \underbrace{\|u_{0,n} - u_0\|_X}_{\to 0} + \int_0^T \underbrace{\|f_n(r) - f(r)\|_X}_{\to 0 \text{ in } L^1} \dd r.
\]
Since the convergence does not depend on $t\in [0,T]$, \( v_n \to u \) uniformly in \( C([0,T];X) \).

\noindent Now decompose the integral difference:
\begin{equation}\label{eq:to0}
\int_s^t \langle f, j_X(u)\rangle \dd r - \int_s^t \langle f_n, j_X(v_n)\rangle \dd r  = \int_s^t \langle f, j_X(u) - j_X(v_n)\rangle \dd r + \int_s^t \langle f-  f_n , j_X(v_n)\rangle \dd r.
\end{equation}
By the norm-to-norm continuity of \( j \) and \( \|v_n - u\|_{C([0,T];X)} \to 0 \), we get pointwise convergence \( \langle f(r), j_X(u(r)) - j_X(v_n(r))\rangle \to 0 \) for a.e. $r \in [0,T]$. Dominated convergence applies as:
\[
|\langle f(r), j_X(u(r)) - j_X(v_n(r))\rangle| \leq \|f(r)\|_X(\|u(r)\|_X + \|v_n(r)\|_X) \leq 2\|f(r)\|_X(\|u\|_{C([0,T];X)} + 1).
\]
We estimate:
\[
|\langle f_n - f, j_X(v_n)\rangle| \leq \|f_n - f\|_X\|v_n\|_X \leq \|f_n - f\|_X(\|u\|_{C([0,T];X)} + 1).
\]
As a consequence, \eqref{eq:to0} vanishes as \( n \to \infty \).

\noindent Taking \( n \to \infty \) in \eqref{eq:energy} hence preserves the inequality:
\[
\|u(t)\|_X^2 - \|u(s)\|_X^2 \leq \lim_{n\to\infty} 2\int_s^t \langle f_n(r), j_X(v_n(r))\rangle \dd r = 2\int_s^t \langle f(r), j_X(u(r))\rangle \dd r.
\]
This completes the proof.
\end{proof}

\section{Main result}
We are now in a position to state our main existence theorem for non-autonomous evolution equations with nonlocal initial conditions and superlinear nonlinearities. The result is formulated in an abstract Banach space setting, where the linear part of the equation is governed by a family of $m$-dissipative operators $\{A(t)\}$ with a common domain. These operators generate a compact evolution family $\{E(t,s)\}$, which is assumed to satisfy suitable continuity and regularity properties, specifically maximal $p$-regularity.

\noindent The nonlinear term $f$ is permitted to exhibit superlinear growth, provided it is measurable in time, continuous with respect to the state variable, and satisfies a dissipativity condition on certain annular regions of the phase space, rather than globally. This allows for a broader class of nonlinearities, including those that are not globally coercive.

\noindent The nonlocal initial condition is described by a continuous operator $g$ acting on the solution, with the additional property that it maps the balls $B_R$ of $C([0,T];X)$, for suitable radii $R$, into the corresponding balls of $X$. This general framework encompasses a wide variety of nonlocal problems, including those with integral or multipoint initial conditions.

\noindent Under these assumptions, we are able to establish the existence of at least one mild solution $u \in C([0,T];X)$ to the nonlocal Cauchy problem, meaning that $u$ satisfies the associated integral equation.

\begin{theorem}
\label{thm:nonlocal}
Let $(Y,\|\cdot\|_Y)$ be a real Banach space and let
$(X,\|\cdot\|_X)$ be a uniformly smooth real Banach space
continuously embedded in $Y$.
Let $A(t)\in\mathcal L(D,X)$, for $t\in[0,T]$, be a family
of densely defined, closed, $m$-dissipative operators with
common domain $D\subset X$, satisfying maximal
$p$-regularity on $[0,T]$ for some $p\in(1,\infty)$.

Moreover, assume that $\evolfamily\subset\mathcal L(X)$
is a compact evolution system generated by $A(\cdot)$
such that:
\begin{itemize}
\item[$(E1)$]
There exists a strongly continuous evolution system on $Y$,
which we still denote by $\evolfamily$, extending
consistently the evolution system on $X$, such that
\[
E(t,s)y\in X
\qquad
\text{for every }y\in Y,\quad 0<s<t\leq T.
\]

\item[$(E2)$]
There exists a nonnegative function $c\in L^r(0,T)$,
with $1\leq r\leq\infty$, such that
\[
\|E(t,s)y\|_X\leq c(t-s)\|y\|_Y
\qquad
\text{for every }y\in Y,\quad 0<s<t\leq T.
\]
\end{itemize}

Let $r'$ be the conjugate exponent of $r$.
Assume that there exist $0\leq r_0<R_0$ and a sequence
of maps
\[
f_n:[0,T]\times X\longrightarrow X
\]
such that, for every $n\in\mathbb N$, the map
$t\mapsto f_n(t,v)$ is strongly measurable for every
$v\in X$, and the map $v\mapsto f_n(t,v)$ is continuous
from $X$ into $X$ for almost every $t\in[0,T]$.
Further, assume that:
\begin{itemize}
\item[$(a1)$]
For every $\rho>0$, there exist nonnegative functions
$\nu_\rho\in L^{r'}(0,T)$ and, for each $n$,
$\nu_{n,\rho}\in L^1(0,T)$ such that
\[
\|f_n(t,v)\|_Y\leq\nu_\rho(t),
\qquad
\|f_n(t,v)\|_X\leq\nu_{n,\rho}(t)
\]
for every $\|v\|_X\leq\rho$, every $n$, and a.e.
$t\in[0,T]$.

\item[$(a2)$]
For almost every $t\in[0,T]$, the sequence
$\{f_n(t,v)\}$ converges in $Y$ for every $v\in X$,
and the family $\{f_n(t,\cdot)\}$ is equicontinuous
from $X$ into $Y$.
\item[$(a3)$]
For every $n$ and a.e. $t\in[0,T]$,
\[
\dualpair{f_n(t,v)}{j_X(v)}\leq0
\qquad
\text{whenever }r_0<\|v\|_X<R_0,
\]
where $j_X$ is the duality map in $X$.
\end{itemize}

Let $g:C([0,T];X)\to X$ satisfy:
\begin{itemize}
\item[$(g1)$]
If $\{u_n\}$ is bounded in $C([0,T];X)$,
$u\in C([0,T];X)$, and
\[
u_n\longrightarrow u
\quad\text{in }C([\delta,T];X)
\quad\text{for every }\delta\in(0,T),
\]
then $g(u_n)\to g(u)$ in $X$.

\item[$(g2)$]
For each $r_0<R<R_0$, we have
\[
\sup_{u\in B_R}\|g(u)\|_X\leq R,
\]
where
\[
B_R:=
\{u\in C([0,T];X):\|u\|_{C([0,T];X)}\leq R\}.
\]
\end{itemize}

\noindent Let $f:[0,T]\times X \to Y$ be defined by $f(t,v)=\lim_n f_n(t,v)$ for a.a. $t\in [0,T]$ and $v\in X.$ Then, for every $R\in(r_0,R_0)$, the nonlocal semilinear
evolution problem \eqref{main-prob}, with this limit
nonlinearity $f$, admits at least one mild solution
$u\in B_R$ satisfying
\[
u(t)=E(t,0)g(u)+\int_0^t E(t,s)f(s,u(s))\,ds,
\qquad t\in[0,T].
\]
\end{theorem}

\begin{proof}
First, we verify the properties of the limit map $f$.
For every fixed $v\in X$, the maps $f_n(\cdot,v)$ are
strongly measurable as $Y$-valued maps, by the continuous
inclusion $X\hookrightarrow Y,$ thus their pointwise limit $f(\cdot,v)$ is strongly measurable.

Fix $t\in[0,T]$ and $v\in X;$ by $(a2)$, for every $\varepsilon>0$ there exists
$\delta>0$ such that
\[
\|f_n(t,w)-f_n(t,v)\|_Y<\varepsilon
\]
for every $n\in \mathbb N$ whenever $$\|w-v\|_X<\delta.$$
Passing to the limit as $n\to\infty$, we obtain
\[
\|f(t,w)-f(t,v)\|_Y\leq\varepsilon.
\]
Thus $f(t,\cdot):X\to Y$ is continuous.
Moreover, whenever $v_n\to v$ in $X$,
\begin{align*}
\|f_n(t,v_n)-f(t,v)\|_Y
&\leq
\|f_n(t,v_n)-f_n(t,v)\|_Y\\
&\quad+\|f_n(t,v)-f(t,v)\|_Y
\longrightarrow0,
\end{align*}
by equicontinuity and pointwise convergence, respectively.
Finally, passing to the limit in $(a1)$ gives
\[
\|f(t,v)\|_Y\leq\nu_\rho(t)
\qquad
\text{whenever }\|v\|_X\leq\rho,
\quad\text{for a.e. }t\in[0,T].
\]

We start by addressing the subproblems
\[
(P_n)\qquad
\begin{cases}
u'(t)=A(t)u(t)+f_n(t,u(t)),
&\text{a.e. }t\in[0,T],\\
u(0)=E\left(\dfrac2n,\dfrac1n\right)g(u).
\end{cases}
\]
\noindent To this end, for $R\in(r_0,R_0)$ fixed,
we consider the operator:
\[
\begin{array}{l}
\Sigma_n:B_R\times[0,1]\to C([0,T];X),\\
\displaystyle
\Sigma_n(q,\lambda)(t)
=
\lambda E(t,0)E(2/n,1/n)g(q)
+\lambda\int_0^t E(t,s)f_n(s,q(s))\,ds,
\end{array}
\]
where $B_R$ is the closed ball in $C([0,T];X)$ defined as:
\[
B_R:=
\{q\in C([0,T];X):\|q\|_{C([0,T];X)}\leq R\}.
\]
Let $t_2>0$, $q\in B_R$ and $\lambda\in[0,1]$.
We evaluate
\begin{align*}
&\|\Sigma_n(q,\lambda)(t_2)-\Sigma_n(q,\lambda)(0)\|_X\\
&\quad\leq
\|(E(t_2,0)-I)E(2/n,1/n)g(q)\|_X\\
&\qquad+
\left\|\int_0^{t_2}E(t_2,s)f_n(s,q(s))\,ds\right\|_X.
\end{align*}
Since $E(0,0)=I$, where $I$ is the identity operator on $X$,
and $E(t,s)$ is strongly continuous, we have:
\[
(E(t_2,0)-I)x\to0
\quad\text{as }t_2\to0
\qquad\text{for every }x\in X.
\]

\noindent Regarding the integral term, by $(a1)$ we obtain
\begin{align*}
&\left\|
\int_0^{t_2}E(t_2,s)f_n(s,q(s))\,ds
\right\|_X\\
&\qquad\leq
\int_0^{t_2}\nu_{n,R}(s)\,ds
\longrightarrow0
\end{align*}
as $t_2\to0.$ Here the convergence follows from $\nu_{n,R}\in L^1(0,T)$
and is uniform for $q\in B_R$, with $n$ fixed.

\noindent Now, let $t_2>t_1>0$ and fix $\delta>0$ such that
$t_1-\delta>0$.
We have:
\begin{align*}
\|\snql(t_2)-\snql(t_1)\|_X
&\leq
\underbrace{
\|(E(t_2,0)-E(t_1,0))E(2/n,1/n)g(q)\|_X
}_{\p1}\\
&\quad+
\underbrace{
\left\|
\int_0^{t_1-\delta}
(E(t_2,s)-E(t_1,s))f_n(s,q(s))\,ds
\right\|_X
}_{\p2}\\
&\quad+
\underbrace{
\left\|
\int_{t_1-\delta}^{t_1}
(E(t_2,s)-E(t_1,s))f_n(s,q(s))\,ds
\right\|_X
}_{\p3}\\
&\quad+
\underbrace{
\left\|
\int_{t_1}^{t_2}E(t_2,s)f_n(s,q(s))\,ds
\right\|_X
}_{\p4}.
\end{align*}
As for $\p1$, with $n$ and $t_1$ fixed, the term tends
to zero as $t_2\downarrow t_1$, uniformly for $q\in B_R$,
by strong continuity and relative compactness of
$E(2/n,1/n)g(B_R)$.

For fixed $\delta$, set
\[
z_q:=
E\left(t_1-\frac{\delta}{2},t_1-\delta\right)
\int_0^{t_1-\delta}
E(t_1-\delta,s)f_n(s,q(s))\,ds.
\]
By $(a1)$ and contractivity,
\[
\left\|
\int_0^{t_1-\delta}
E(t_1-\delta,s)f_n(s,q(s))\,ds
\right\|_X
\leq
\int_0^{t_1-\delta}\nu_{n,R}(s)\,ds.
\]
Thus $\{ \int_0^{t_1-\delta} E(t_1-\delta,s)f_n(s,q(s))\,ds
:q\in B_R \}$ is a bounded set.
Since the operator $E\left(t_1-\frac{\delta}{2},t_1-\delta\right)$ is compact, the set
\[
\mathcal K:=\overline{\{z_q:q\in B_R\}}
\]
is then compact in $X$.
We recall that the strong continuity and contractivity imply the uniform continuity of the evolution family $\{ E(t,s)\}$ on compact sets (see \cite[Lemma I.5.2]{EngelNagel2000}). Therefore,
\[
\p2
\leq
\sup_{z\in\mathcal K}
\left\|
\left(
E\left(t_2,t_1-\frac{\delta}{2}\right)
-
E\left(t_1,t_1-\frac{\delta}{2}\right)
\right)z
\right\|_X
\longrightarrow0
\]
as $t_2\downarrow t_1.$\\
For $\p3$, notice that
\[
\p3\leq
2\int_{t_1-\delta}^{t_1}\nu_{n,R}(s)\,ds.
\]
Lastly,
\[
\p4\leq
\int_{t_1}^{t_2}\nu_{n,R}(s)\,ds
\longrightarrow0
\]
when $t_2\downarrow t_1$ by the absolute continuity of the integral.
Thus
\[
\limsup_{t_2 \to t_1^+}
\|\snql(t_2)-\snql(t_1)\|_X\leq 2\int_{t_1-\delta}^{t_1}\nu_{n,R}(s)\,ds \to 0
\]
as $\delta \to 0,$ uniformly on $q\in B_R$ and $\lambda \in [0,1].$ 

\noindent Now fix $t_2\in(0,T]$ and let $t_1\uparrow t_2$.
Choose
\[
0<\delta<\frac{t_2}{2},
\qquad
t_2-\frac{\delta}{2}<t_1<t_2.
\]
For fixed $\delta$, set
\[
z_q:=
E\left(t_2-\frac{\delta}{2},t_2-\delta\right)
\int_0^{t_2-\delta}
E(t_2-\delta,s)f_n(s,q(s))\,ds.
\]
By $(a1)$ and contractivity,
\[
\left\|
\int_0^{t_2-\delta}
E(t_2-\delta,s)f_n(s,q(s))\,ds
\right\|_X
\leq
\int_0^{t_2-\delta}\nu_{n,R}(s)\,ds.
\]
Since $E(t_2-\delta/2,t_2-\delta)$ is compact, the set
\[
\mathcal K:=\overline{\{z_q:q\in B_R\}}
\]
is compact in $X$.

Splitting both integrals at $t_2-\delta$ and using
the evolution property, we obtain
\begin{align*}
&\|\Sigma_n(q,\lambda)(t_2)
-\Sigma_n(q,\lambda)(t_1)\|_X\\
&\quad\leq
\|(E(t_2,0)-E(t_1,0))E(2/n,1/n)g(q)\|_X\\
&\qquad+
\left\|
\left(
E\left(t_2,t_2-\frac{\delta}{2}\right)
-
E\left(t_1,t_2-\frac{\delta}{2}\right)
\right)z_q
\right\|_X\\
&\qquad+
2\int_{t_2-\delta}^{t_2}\nu_{n,R}(s)\,ds
\end{align*}
and the same reasoning as before shows that $\lim_{t_1 \to t_2^-} \|\Sigma_n(q,\lambda)(t_2)
-\Sigma_n(q,\lambda)(t_1)\|_X = 0$ uniformly.

\noindent Hence we showed that $\Sigma_n$ is well defined
as a map from $B_R\times[0,1]$ to $\C{X}$ and that the family \[
\{\snql:(q,\lambda)\in B_R\times[0,1]\}
\]
is equicontinuous.

\noindent As for compactness of $\Sigma_n$, we apply
the Ascoli--Arzel\`a theorem and it remains to show that the fiber
\[
\Phi(t):=
\{\snql(t):(q,\lambda)\in B_R\times[0,1]\}
\]
is relatively compact for every $t\in[0,T]$.

\noindent For $t=0$, we have
\[
\Phi(0)=
\{\lambda E(2/n,1/n)g(q):
(q,\lambda)\in B_R\times[0,1]\},
\]
which is relatively compact by compactness of
$E(2/n,1/n)$ and boundedness of $g(B_R)$.
For fixed $t>0$, choose $0<\delta<t$ and let
$P_\delta:X\to X$ be the compact operator defined by
\[
P_\delta x:=E(t,t-\delta)x.
\]
A computation shows that
\begin{align*}
\Sigma_n(q,\lambda)(t)
&=
\lambda\left(
E(t,0)E(2/n,1/n)g(q)
+\int_0^t E(t,s)f_n(s,q(s))\,ds
\right)\\
&=
\lambda E(t,t-\delta)
\left(
E(t-\delta,0)E(2/n,1/n)g(q)
+\int_0^{t-\delta}E(t-\delta,s)f_n(s,q(s))\,ds
\right)\\
&\quad+
\lambda\int_{t-\delta}^t E(t,s)f_n(s,q(s))\,ds\\
&=
P_\delta\bigl(\Sigma_n(q,\lambda)(t-\delta)\bigr)
+\lambda\int_{t-\delta}^t E(t,s)f_n(s,q(s))\,ds.
\end{align*}
Observe that $P_\delta(\Phi(t-\delta))$ is relatively
compact in $X$, since $P_\delta$ is compact and
$\Phi(t-\delta)$ is bounded.
Moreover,
\[
\left\|
\lambda\int_{t-\delta}^t E(t,s)f_n(s,q(s))\,ds
\right\|_X
\leq
\int_{t-\delta}^t\nu_{n,R}(s)\,ds
=:\varepsilon(\delta),
\]
where $\varepsilon(\delta)\to0$ as $\delta\to 0$
by the absolute continuity of the integral.

\noindent Let $\chi$ be the Hausdorff measure of
noncompactness in $X$.
By the above computations,
\[
\chi(\Phi(t))
\leq
\chi\bigl(P_\delta(\Phi(t-\delta))\bigr)
+\varepsilon(\delta)
=
\varepsilon(\delta).
\]
Since the left-hand side does not depend on $\delta$,
letting $\delta\downarrow0$ gives $\chi(\Phi(t))=0$.
Thus the fiber is relatively compact, as required.

This proves that $\Sigma_n$
has relatively compact range in $C([0,T];X)$.

We next verify continuity of $\Sigma_n$ with respect
to $(q,\lambda)$, with $n$ fixed.
Let $\{q_j\}\subset B_R$, $q\in B_R$ and
$\{\lambda_j\}\subset[0,1]$ satisfy
\[
q_j\to q\quad\text{in }C([0,T];X),
\qquad
\lambda_j\to\lambda\quad\text{in }[0,1].
\]
The sequence $\{q_j\}$ is bounded and converges to $q$
in $C([\delta,T];X)$ for every $\delta\in(0,T)$.
Thus $(g1)$ gives
\[
g(q_j)\longrightarrow g(q)\qquad\text{in }X.
\]

Moreover, $q_j(s)\to q(s)$ in $X$ for every $s\in[0,T]$.
By continuity of $f_n(s,\cdot)$,
\[
f_n(s,q_j(s))\longrightarrow f_n(s,q(s))
\qquad\text{in }X
\]
for a.e. $s\in[0,T]$.
Since $q_j,q\in B_R$, assumption $(a1)$ gives
\[
\|f_n(s,q_j(s))-f_n(s,q(s))\|_X
\leq2\nu_{n,R}(s).
\]
As $\nu_{n,R}\in L^1(0,T)$, dominated convergence yields
\[
\int_0^T
\|f_n(s,q_j(s))-f_n(s,q(s))\|_X\,ds
\longrightarrow0.
\]

To estimate the difference between the images, write
\begin{align*}
&\Sigma_n(q_j,\lambda_j)(t)-\Sigma_n(q,\lambda)(t)\\
&\quad=
(\lambda_j-\lambda)
\left(
E(t,0)E(2/n,1/n)g(q_j)
+\int_0^t E(t,s)f_n(s,q_j(s))\,ds
\right)\\
&\qquad+
\lambda E(t,0)E(2/n,1/n)\bigl(g(q_j)-g(q)\bigr)\\
&\qquad+
\lambda\int_0^t E(t,s)
\bigl(f_n(s,q_j(s))-f_n(s,q(s))\bigr)\,ds.
\end{align*}
By contractivity, $(g2)$ and $(a1)$,
\begin{align*}
&\|\Sigma_n(q_j,\lambda_j)(t)-\Sigma_n(q,\lambda)(t)\|_X\\
&\quad\leq
|\lambda_j-\lambda|
\left(R+\int_0^T\nu_{n,R}(s)\,ds\right)
+\|g(q_j)-g(q)\|_X\\
&\qquad+
\int_0^T
\|f_n(s,q_j(s))-f_n(s,q(s))\|_X\,ds.
\end{align*}
The right-hand side is independent of $t$ and tends
to zero as $j\to\infty$.
Taking the supremum over $t\in[0,T]$, we obtain
\[
\|\Sigma_n(q_j,\lambda_j)-\Sigma_n(q,\lambda)\|_{C([0,T];X)}
\longrightarrow0.
\]
Thus $\Sigma_n$ is continuous.

As the last ingredient to apply Theorem \ref{thm:L-S},
we show that no fixed points lie on the boundary of
$B_R$ for $\lambda\in[0,1)$.
Suppose the contrary, and let $q\in\partial B_R$ satisfy
$q=\Sigma_n(q,\lambda)$ for some $\lambda\in[0,1)$.
Then $q$ is the mild solution of the Cauchy problem
\[
\begin{cases}
w'(t)=A(t)w(t)+\lambda f_n(t,q(t)),
&\text{a.e. }t\in[0,T],\\
w(0)=\lambda E\left(\dfrac2n,\dfrac1n\right)g(q).
\end{cases}
\]
By $(g2)$ and contractivity,
\[
\|q(0)\|_X
=
\lambda
\left\|E\left(\frac2n,\frac1n\right)g(q)\right\|_X
\leq\lambda R<R.
\]
Since $q\in\partial B_R$, the number
\[
t_0:=\min\{t\in[0,T]:\|q(t)\|_X=R\}
\]
is well defined and positive.
By continuity of $q$, there exists $s_0\in[0,t_0)$
such that
\[
r_0<\|q(s)\|_X<R
\qquad
\text{for every }s\in[s_0,t_0).
\]
By Proposition \ref{prop:energy},
\[
\|q(t_0)\|_X^2-\|q(s_0)\|_X^2
\leq
2\lambda\int_{s_0}^{t_0}
\dualpair{f_n(s,q(s))}{j_X(q(s))}\,ds.
\]
Assumption $(a3)$ implies that the integral is nonpositive.
Therefore,
\[
R^2=\|q(t_0)\|_X^2
\leq\|q(s_0)\|_X^2<R^2,
\]
a contradiction.

By Theorem \ref{thm:L-S}, $\Sigma_n(\cdot,1)$ has a fixed
point $u_n\in B_R$, which is a mild solution of $(P_n)$.
In particular,
\[
u_n(t)
=
E(t,0)E\left(\frac2n,\frac1n\right)g(u_n)
+\int_0^t E(t,s)f_n(s,u_n(s))\,ds.
\]

We now obtain uniform estimates over $n\in \mathbb N .$
By $(E2)$ and $(a1)$,
\[
\|E(t,s)f_n(s,u_n(s))\|_X
\leq c(t-s)\nu_R(s)
\qquad
\text{for a.e. }s<t.
\]
For $0<h\leq T$, set
\[
\varepsilon(h):=
\sup_{t\in[0,T]}
\int_{\max\{0,t-h\}}^t c(t-s)\nu_R(s)\,ds.
\]
If $1\leq r<\infty$, H\"older's inequality gives for $h\downarrow 0$
\[
\varepsilon(h)
\leq
\|c\|_{L^r(0,h)}
\|\nu_R\|_{L^{r'}(0,T)}
\longrightarrow0.
\]
If $r=\infty$, then analogously 
\[
\varepsilon(h)
\leq
\|c\|_{L^\infty(0,T)}
\sup_{t\in[0,T]}
\int_{\max\{0,t-h\}}^t\nu_R(s)\,ds
\longrightarrow0
\]
by the absolute continuity of the integral.

For fixed $t>0$ and $0<h<t$, the mild solution formula gives
\[
u_n(t)=E(t,t-h)u_n(t-h)
+\int_{t-h}^t E(t,s)f_n(s,u_n(s))\,ds,
\]
and hence
\[
\|u_n(t)-E(t,t-h)u_n(t-h)\|_X
\leq\varepsilon(h).
\]
Consequently,
\begin{align*}
\chi\bigl(\{u_n(t):n\in\mathbb N\}\bigr)
&\leq
\chi\bigl(
E(t,t-h)\{u_n(t-h):n\in\mathbb N\}
\bigr)
+\varepsilon(h).
\end{align*}
Since $\|u_n(t-h)\|_X\leq R$ and $E(t,t-h)$ is compact,
the first term on the right is zero.
Letting $h\downarrow0$, we obtain
\[
\chi\bigl(\{u_n(t):n\in\mathbb N\}\bigr)=0.
\]
Hence $\{u_n(t):n\in\mathbb N\}$ is relatively compact
for every $t>0$.

We now prove equicontinuity on $[\delta,T]$.
Fix $\delta\in(0,T)$, $t_0\in[\delta,T]$, and
$0<h<\delta/2$.
For $t\in[\delta,T]$ with $|t-t_0|<h/2$, the evolution
property gives
\begin{align*}
u_n(t)
&=
E(t,t_0-h)u_n(t_0-h)
+\int_{t_0-h}^t E(t,s)f_n(s,u_n(s))\,ds,\\
u_n(t_0)
&=
E(t_0,t_0-h)u_n(t_0-h)
+\int_{t_0-h}^{t_0}E(t_0,s)f_n(s,u_n(s))\,ds.
\end{align*}
Since $t-(t_0-h)<3h/2$, we have
\begin{align*}
\|u_n(t)-u_n(t_0)\|_X
&\leq
\|(E(t,t_0-h)-E(t_0,t_0-h))u_n(t_0-h)\|_X\\
&\quad+
\left\|\int_{t_0-h}^t
E(t,s)f_n(s,u_n(s))\,ds\right\|_X\\
&\quad+
\left\|\int_{t_0-h}^{t_0}
E(t_0,s)f_n(s,u_n(s))\,ds\right\|_X\\
&\leq
\|(E(t,t_0-h)-E(t_0,t_0-h))u_n(t_0-h)\|_X\\
&\quad+\varepsilon(3h/2)+\varepsilon(h).
\end{align*}
For fixed $h$, the set
$\{u_n(t_0-h):n\in\mathbb N\}$ is relatively compact.
Strong continuity and contractivity therefore imply
\[
\sup_n
\|(E(t,t_0-h)-E(t_0,t_0-h))u_n(t_0-h)\|_X
\longrightarrow0
\]
as $t\to t_0.$ Consequently,
\[
\limsup_{t\to t_0}
\sup_n\|u_n(t)-u_n(t_0)\|_X
\leq\varepsilon(3h/2)+\varepsilon(h).
\]
Letting $h\downarrow0$, we obtain equicontinuity
on $[\delta,T]$.

By the Ascoli--Arzel\`a theorem and a Cantor diagonal
argument, there exist a subsequence, still denoted by
$\{u_n\}$, and $u\in C((0,T];X)$ such that
\[
u_n\longrightarrow u
\quad\text{in }C([\delta,T];X)
\quad\text{for every }\delta\in(0,T).
\]
In particular, $\|u(t)\|_X\leq R$ for every $t>0$.

Set
\[
x_n:=E\left(\frac2n,\frac1n\right)g(u_n).
\]
By $(g2)$ and contractivity, $\|x_n\|_X\leq R$.
Since $X$ is reflexive, being uniformly smooth,
passing to a further subsequence we may assume that
\[
x_n\rightharpoonup x\qquad\text{in }X.
\]
Compactness of $E(t,0)$ implies
\[
E(t,0)x_n\longrightarrow E(t,0)x
\qquad\text{in }X,\quad t>0.
\]

Regarding the integral term, for almost every $s\in(0,T)$,
\begin{align*}
\|f_n(s,u_n(s))-f(s,u(s))\|_Y
&\leq
\|f_n(s,u_n(s))-f_n(s,u(s))\|_Y\\
&\quad+
\|f_n(s,u(s))-f(s,u(s))\|_Y
\longrightarrow0,
\end{align*}
by equicontinuity and pointwise convergence in $(a2)$.
Moreover, by $(a1)$ and the corresponding bound for $f$,
\[
\left\|
E(t,s)\bigl(f_n(s,u_n(s))-f(s,u(s))\bigr)
\right\|_X
\leq2c(t-s)\nu_R(s).
\]
For fixed $t>0$, the right-hand side is integrable on
$(0,t)$ by H\"older's inequality.
The dominated convergence theorem therefore yields
\[
\int_0^t E(t,s)f_n(s,u_n(s))\,ds
\longrightarrow
\int_0^t E(t,s)f(s,u(s))\,ds
\qquad\text{in }X.
\]
Passing to the limit in the formula for $u_n$, we obtain
\[
u(t)=E(t,0)x+\int_0^t E(t,s)f(s,u(s))\,ds,
\qquad t>0.
\]

Furthermore,
\[
\left\|
\int_0^t E(t,s)f(s,u(s))\,ds
\right\|_X
\leq\varepsilon(t)\longrightarrow0
\]
as $t\to 0.$ Strong continuity of $E(t,0)$ therefore shows that $u$
extends continuously to $[0,T]$ by setting $u(0)=x.$
Hence $u\in B_R$.

We can now apply $(g1)$ to conclude that
\[
g(u_n)\longrightarrow g(u)\qquad\text{in }X.
\]
Using contractivity and strong continuity,
\begin{align*}
\|x_n-g(u)\|_X
&\leq
\|g(u_n)-g(u)\|_X\\
&\quad+
\left\|
\left(E\left(\frac2n,\frac1n\right)-I\right)g(u)
\right\|_X
\longrightarrow0.
\end{align*}
Consequently, $x=g(u)$, and
\[
u(t)=E(t,0)g(u)+\int_0^t E(t,s)f(s,u(s))\,ds,
\qquad t\in[0,T].
\]
This shows that $u$ is a mild solution of
\eqref{main-prob}.
\end{proof}

\begin{corollary}
\label{cor:regularized-dissipativity}
Let $X$, $Y$, $A(\cdot)$ and the evolution family
$\evolfamily$ satisfy the operator assumptions of
Theorem \ref{thm:nonlocal}, including $(E1)$ and $(E2)$.
Let $f:[0,T]\times X\to Y$ satisfy:
\begin{itemize}
\item[$(f1)$]
For every fixed $v\in X$, the map
$t\mapsto f(t,v)$ is strongly measurable.

\item[$(f2)$]
For almost every $t\in[0,T]$, the map
$f(t,\cdot):X\to Y$ is continuous.

\item[$(f3)$]
For every $\rho>0$, there exists a nonnegative function
$\nu_\rho\in L^{r'}(0,T)$ such that
\[
\|f(t,v)\|_Y\leq\nu_\rho(t)
\qquad
\text{whenever }\|v\|_X\leq\rho,
\quad\text{for a.e. }t\in[0,T].
\]

\item[$(f4)$]
Two real numbers $0\leq r_0<R_0$ and a natural number
$\overline n>0$ exist such that
\begin{equation}
\label{dissipative}
\dualpair{E\left(\frac2n,\frac1n\right)f(t,v)}{j_X(v)}
\leq0
\end{equation}
for every $n\geq\overline n$, every $v\in X$ with
$r_0<\|v\|_X<R_0$, and a.e. $t\in[0,T]$.
\end{itemize}
Assume also that $g:C([0,T];X)\to X$ satisfies
$(g1)$ and $(g2)$ of Theorem \ref{thm:nonlocal},
with the above $r_0$ and $R_0$.

Then, for every $R\in(r_0,R_0)$, problem
\eqref{main-prob} admits at least one mild solution
$u\in B_R$ satisfying
\[
u(t)=E(t,0)g(u)+\int_0^t E(t,s)f(s,u(s))\,ds,
\qquad t\in[0,T].
\]
\end{corollary}

\begin{proof}
For $n\geq\overline n$ sufficiently large that $2/n\leq T$,
set
\[
f_n(t,v):=E\left(\frac2n,\frac1n\right)f(t,v).
\]
We verify the assumptions of Theorem \ref{thm:nonlocal}.

By the evolution property, contractivity on $X$ and $(E2)$,
\[
K_n:=
\left\|E\left(\frac2n,\frac1n\right)\right\|_{\mathcal L(Y,X)}
\leq n\int_0^{1/n}c(h)\,dh<\infty.
\]
Thus $E(2/n,1/n):Y\to X$ is bounded.
Consequently, $(f1)$ and $(f2)$ imply that
$t\mapsto f_n(t,v)$ is strongly measurable as an
$X$-valued map for every $v\in X$, and
$f_n(t,\cdot):X\to X$ is continuous for almost every $t$.

Moreover, strong continuity of the evolution family on $Y$
and the uniform boundedness principle give
\[
M_Y:=
\sup_{\substack{n\in\mathbb N\\2/n\leq T}}
\left\|E\left(\frac2n,\frac1n\right)\right\|_{\mathcal L(Y)}
<\infty.
\]
For every $\rho>0$, assumption $(f3)$ therefore yields
\[
\|f_n(t,v)\|_Y\leq M_Y\nu_\rho(t),
\qquad
\|f_n(t,v)\|_X\leq K_n\nu_\rho(t)
\]
whenever $\|v\|_X\leq\rho$.
Since $\nu_\rho\in L^{r'}(0,T)\subset L^1(0,T)$,
condition $(a1)$ follows.

To verify $(a2)$, first observe that, for every $v\in X$
and almost every $t$,
\[
f_n(t,v)=E\left(\frac2n,\frac1n\right)f(t,v)
\longrightarrow f(t,v)
\qquad\text{in }Y
\]
by strong continuity on $Y$.
Furthermore,
\[
\|f_n(t,w)-f_n(t,v)\|_Y
\leq M_Y\|f(t,w)-f(t,v)\|_Y.
\]
For almost every $t$, continuity of $f(t,\cdot)$
therefore implies equicontinuity of the family
$\{f_n(t,\cdot)\}$ from $X$ into $Y$.
Thus $(a2)$ holds, and its limit map is precisely $f$.

Finally, by $(f4)$,
\[
\dualpair{f_n(t,v)}{j_X(v)}
=
\dualpair{E\left(\frac2n,\frac1n\right)f(t,v)}{j_X(v)}
\leq0
\]
whenever $r_0<\|v\|_X<R_0$.
Hence $(a3)$ holds for all sufficiently large $n$.

Thus applying
Theorem \ref{thm:nonlocal} gives the required mild solution.
\end{proof}

\noindent Now, we state an equivalent formulation of problem \eqref{main-prob} in order to give an alternative condition to $(f4)$.

\begin{corollary}
\label{ex-cor}
Let $(Y,\|\cdot\|_Y)$ be a real Banach space and let
$(X,\|\cdot\|_X)$ be a uniformly smooth real Banach space
continuously embedded in $Y$.
Let $A(t)\in\mathcal L(D,X)$, for $t\in[0,T]$, be a family
of densely defined, closed, $m$-dissipative operators with
common domain $D\subset X$, satisfying maximal
$p$-regularity.
Assume that $A(\cdot)$ generates a compact evolution system
$\evolfamily\subset\mathcal L(X)$ satisfying $(E1)$ and $(E2)$
of Theorem \ref{thm:nonlocal}.
Let $f:[0,T]\times X\to Y$ satisfy $(f1)$, $(f2)$ and $(f3)$
of Corollary \ref{cor:regularized-dissipativity}.

Moreover, assume that there exist $\lambda>0$,
$0\leq r_0<R_0$ and $\overline n\in\mathbb N$ such that:
\begin{itemize}
\item[$(f4')$]
For every $n\geq\overline n$, every $v\in X$ with
$r_0<\|v\|_X<R_0$, and a.e. $t\in[0,T]$,
\begin{equation}
\label{dissipative-2}
\dualpair{
e^{-\lambda t}E\left(\frac2n,\frac1n\right)
f(t,e^{\lambda t}v)-\lambda v
}{j_X(v)}
\leq0.
\end{equation}
\end{itemize}

Let $g:C([0,T];X)\to X$ satisfy $(g1)$ of
Theorem \ref{thm:nonlocal} and:
\begin{itemize}
\item[$(g2_\lambda)$]
For every $R\in(r_0,R_0)$,
\[
\sup_{v\in B_R}\|g(e^{\lambda\cdot}v)\|_X\leq R,
\]
where
\[
B_R:=
\{v\in C([0,T];X):\|v\|_{C([0,T];X)}\leq R\}.
\]
\end{itemize}

Then, for every $R\in(r_0,R_0)$, problem
\eqref{main-prob} has at least one mild solution
$u\in C([0,T];X)$ satisfying
\[
\sup_{t\in[0,T]}e^{-\lambda t}\|u(t)\|_X\leq R.
\]
\end{corollary}
\begin{proof}
Set
\[
\widehat g(v):=g(e^{\lambda\cdot}v),
\qquad
\widehat f_n(t,v):=
e^{-\lambda t}E\left(\frac2n,\frac1n\right)
f(t,e^{\lambda t}v)-\lambda v.
\]
As in the proof of
Corollary \ref{cor:regularized-dissipativity},
the maps
\[
(t,v)\longmapsto
e^{-\lambda t}E\left(\frac2n,\frac1n\right)
f(t,e^{\lambda t}v)
\]
are strongly measurable in $t$, continuous in $v$
as $X$-valued maps, and satisfy the bounds in $(a1)$.
For almost every $t$, they are equicontinuous from
$X$ into $Y$ and converge pointwise in $Y$ to
\[
e^{-\lambda t}f(t,e^{\lambda t}v).
\]
Subtracting $\lambda v$ preserves these properties,
by the continuous inclusion $X\hookrightarrow Y$.
Thus $\widehat f_n$ satisfies $(a1)$ and $(a2)$,
with limit map
\[
\widehat f(t,v)
=
e^{-\lambda t}f(t,e^{\lambda t}v)-\lambda v.
\]
Moreover, $(f4')$ is precisely $(a3)$ for $\widehat f_n$.

Multiplication by $e^{\lambda t}$ preserves boundedness
in $C([0,T];X)$ and convergence in $C([\delta,T];X)$
for every $\delta>0$.
Consequently, $(g1)$ for $g$ implies $(g1)$ for
$\widehat g$, while $(g2_\lambda)$ gives $(g2)$
for $\widehat g$.

By Theorem \ref{thm:nonlocal}, there exists $v\in B_R$
satisfying
\[
v(t)=E(t,0)\widehat g(v)
+\int_0^t E(t,s)\widehat f(s,v(s))\,ds.
\]
The equivalent mild formulation associated with
$A(t)-\lambda I$ gives
\[
v(t)=
e^{-\lambda t}E(t,0)g(e^{\lambda\cdot}v)
+\int_0^t e^{-\lambda(t-s)}E(t,s)e^{-\lambda s}
f(s,e^{\lambda s}v(s))\,ds.
\]
Setting $u(t):=e^{\lambda t}v(t)$, we obtain
\[
u(t)=E(t,0)g(u)+\int_0^t E(t,s)f(s,u(s))\,ds.
\]
Thus $u$ is a mild solution of \eqref{main-prob}, and
\[
\sup_{t\in[0,T]}e^{-\lambda t}\|u(t)\|_X
=
\|v\|_{C([0,T];X)}
\leq R.
\]
\end{proof}

\section{Applications}
\label{ex:nonlocal-superlinear}
In this section, we illustrate the applicability of our main result, by providing some examples of evolution operators, nonlinearities and non local initial conditions arising in the field of parabolic partial differential equations, that satisfy the conditions required to apply the abstract theory presented.

\subsection{Evolution operators}
\label{evolution-operator}
In this subsection we provide two examples of families of linear operators satisfying conditions $(E1)$ and $(E2)$ as well as the maximal $p$-regularity.

\subsubsection{The time-dependent Laplacian}
\label{t-Laplacian}

Let $\Omega \subset \mathbb{R}^d$ ($d = 1,2$ or $3$) be a bounded domain with Lipschitz boundary. Given a map $u:[0,T] \times \Omega \to \mathbb{R}$, we consider the following operator:
\begin{equation}
    \label{D}
D_t u(t,x)= \nabla_x\!\cdot\!\bigl(a(t,x)\,\nabla_x u(t,x)\bigr)-b(t,x)u(t,x),
\end{equation}
where the coefficients \( a(t,x) \) and \( b(t,x) \) satisfy the following conditions:
    \begin{itemize}
        \item $a(\cdot,\cdot) \in C\bigl([0,T]\times\Omega\bigr)$ and 
        $0<\lambda\le a(t,x)\le \Lambda$.
        \item $b(\cdot,\cdot)\in L^\infty\!\bigl([0,T]\times \Omega\bigr)$ with 
        $b(t,x)\ge 0$.
        \item For any $t,s \in [0,T]$ and $x\in \Omega,$  \[
        |a(t,x) - a(s,x)| + |b(t,x)-b(s,x)| \leq \eta(|t - s|)
        \]
        where $\eta: [0,T] \to [0, \infty)$ is a non-decreasing function such that
        \[
        \int_0^T \frac{\eta(t)}{t^{3/2}} \, dt < \infty.
        \]
    \end{itemize}
   
\noindent In order to associate to the parametric operator defined in \eqref{D} a family of abstract linear operators $\{A(t)\}$, $t \in [0,T]$, we introduce a bilinear form $\mathbf{a}(t,\cdot,\cdot)$ on $H^1_0(\Omega)$ by
\[
\mathbf{a}(t,u,v) = \int_{\Omega} a(t,x) \nabla_x u(x) \cdot \nabla_x v(x) \, dx + \int_{\Omega} b(t,x) u(x) v(x) \, dx,
\]
for all \( u, v \in H^1_0(\Omega) \). Observe that the bilinear form is continuous and coercive, i.e., there exist constants \( \mu, M > 0 \) such that
\begin{itemize}
    \item \( \mathbf{a}(t,u,u) \geq \mu \|u\|^2_{H^1_0(\Omega)} \) for all \( u \in H^1_0(\Omega) \),
    \item \( |\mathbf{a}(t,u,v)| \leq M \|u\|_{H^1_0(\Omega)} \|v\|_{H^1_0(\Omega)} \) for all \( u, v \in H^1_0(\Omega) \).
\end{itemize}
This implies that the bilinear form generates a (possibly unbounded) linear operator \( A(t) \) on \( L^2(\Omega) \) defined by
\[  \langle -A(t)u,v \rangle_{L^2(\Omega)} := \mathbf{a}(t,u,v) \qquad \text{for all }v\in H^{1}_0(\Omega)\]
with domain \( D(A(t)) = \{u \in H^1_0(\Omega) : A(t)u \in L^2(\Omega)\} \). The operator \( A(t) \) is then closed with domain dense in $L^2(\Omega)$ (see e.g. \cite{arendt}).
The $m$-dissipativity of the operator \( A(t) \) follows from the properties of the bilinear form \( \mathbf{a}(t,\cdot,\cdot) \). In particular, we have that
\[
\langle -A(t)u,u \rangle_{L^2(\Omega)} = \mathbf{a}(t,u,u) \geq \mu \|u\|^2_{H^1_0(\Omega)} \geq 0, \]
for all \( u \in D(A(t)) \). Also, the maximality of the operator \( A(t) \) follows from standard results. In particular, for every \( \lambda > 0 \), the resolvent operator \( (\lambda I - A(t))^{-1} \) is well-defined, bounded, and satisfies:
\[
\|(\lambda I - A(t))^{-1}\|_{\mathcal{L}(L^2(\Omega))} \leq \frac{1}{\lambda}.
\]
This ensures that \( A(t) \) is \( m \)-dissipative.
As for the maximal \( p \)-regularity, for $p=2$ in our case, we rely on Theorem 2 in \cite{Ouhabaz15}.
Indeed we observe that $\mathbf{a}(t,\cdot,\cdot)$ satisfies the additional assumption:
\[
|\mathbf{a}(t; u, v) - \mathbf{a}(s; u, v)| \leq \eta(|t - s|)\|u\|_{H^1_0(\Omega)} \|v\|_{H^1_0(\Omega)}
\]
where $\eta: [0,T] \to [0, \infty)$ is a non-decreasing function such that
\begin{equation}
    \label{cond}
\int_0^T \frac{\eta(t)}{t^{3/2}} \, dt < \infty,
\end{equation}
due to the properties of the coefficients \( a(t,x) \) and \( b(t,x) \). 

For the general case $X=L^p(\Omega)$, $1<p<\infty$, assume in addition that $\Omega$
has $C^{1,1}$ boundary and $a\in C([0,T];W^{1,\infty}(\Omega))$.
The Dirichlet realizations have common domain
$D_p=W^{2,p}(\Omega)\cap W^{1,p}_0(\Omega)$, and each operator $A(t),$ for $t \in [0,T]$ fixed,
has maximal $p$-regularity (see \cite[Section~6.2.9]{Arendt2004}). Moreover, for $u\in D_p$,
\[
\|(A(t)-A(s))u\|_{L^p}
\le C\|a(t)-a(s)\|_{W^{1,\infty}}\|u\|_{W^{2,p}}
   +2\|b\|_{L^\infty}\|u\|_{L^p}.
\]
Thus $A(\cdot)$ is relatively continuous, and
\cite[Theorem~2.7]{ArendtChillFornaro2007} yields non-autonomous maximal $p$-regularity.

\paragraph{Construction of the evolution family $\{E(t,s)\}$ and its properties.}

\noindent By following standard results (see e.g. \cite{SaniLaasri19, LaasriMugnolo19}), we construct an evolution family \( \{E(t,s)\}_{0\leq s\leq t\leq T} \) of strongly continuous operators.

\noindent To prove the compactness of the evolution family, observe that Theorem 3 in \cite[p.356]{Evans10} guarantees that for any \( t > s \) and $u_0 \in L^2(\Omega),$
$E(t,s)u_0 \in H^1_0(\Omega).$ \\The compact embedding \( H^1_0(\Omega) \hookrightarrow L^2(\Omega) \) implies then the compactness of the operator \( E(t,s) \) in \( L^2(\Omega) \).

\noindent Properties $(E1)$ and $(E2)$ follow from the results contained in \cite{LaasriMugnolo19}. 

\noindent In particular, Lemma 6.6 in \cite{LaasriMugnolo19} ensures that the evolution family can be extended to $L^q(\Omega)$ for $q\in(1,+\infty).$ This ensures in particular that for any fixed $q\in(1,2]$ $\{E(t,s)\}\subset \mathcal{L}(L^q(\Omega))$ and that $E(t,s)x\in L^2(\Omega)$ for any $x\in L^q(\Omega).$ As it will be used later, we point out that $\{E(t,s)\}$ is also positive as stated by Proposition $3.4$ in \cite{LaasriMugnolo19}.

\noindent Assumption $(E2)$ follows from Theorem 4.5 in \cite{LaasriMugnolo19}, with $c(\tau)=C_0 e^{\omega \tau} \tau^{-\frac{d^2}{2(d+2)}} \in L^1([0,T])$ for some $C_0>0$ and $\omega\in \mathbb{R},$ as $D=H^1_0(\Omega)$ satisfies the Gagliardo-Nirenberg inequality due to the boundedness and regularity of the domain.

\noindent According to what we have seen up to now, it is reasonable to fix $X=L^2(\Omega)$ and $Y=L^q(\Omega),$ for some $q\in(1,2]$, in order to have conditions $(E1)$ and $(E2)$ verified.  

\subsubsection{Generalization of fractional Laplacian}
\label{fractional-Laplacian}

Let $\Omega \subset \mathbb{R}^d$, $d \geq 2$ be a bounded domain with Lipschitz boundary. As a second example, we consider the $t$-dependent generalization of the fractional Laplacian introduced in \cite{CreoLancia2024}. Namely, for every fixed $t \in [0,T]$ and $u:[0,T] \times \Omega \to \mathbb{R}$ the operator $\mathcal{B}^{s,t}_\Omega$ is defined as
\[
\mathcal{B}^{s,t}_\Omega u(t,x)=\displaystyle\frac{s2^{2s}\Gamma\left(\frac{d+2s}{2}\right)}{\pi^{\frac{d}{2}} \Gamma(1-s)} \displaystyle\lim_{\varepsilon \to 0^+}\int_{y \in \Omega:|x-y|>\varepsilon} K(t,x,y)\frac{u(t,x)-u(t,y)}{|x-y|^{d+2s}}\,dy, \quad u(t,\cdot) \in H^s(\Omega),
\]
where $s \in (0,1)$, with $1 < 2s < d$, $\Gamma$ is the Euler function and $K:[0,T] \times \Omega \times \Omega \to \mathbb{R}$ is a measurable map such that
\begin{itemize}
    \item[(K1)] for every $t \in [0,T]$, $K(t,\cdot,\cdot)$ is symmetric;
    \item[(K2)] there exist two constants $k_1, k_2 > 0$ such that $k_1 \leq K(t,x,y) \leq k_2$ for every $t \in [0,T]$, and $x,y \in \Omega$;
    \item[(K3)] there exists $\theta \in (\frac{1}{2},1)$ and $C > 0$ such that $|K(t,x,y)-K(s,x,y)| \leq C |t-s|^\theta$ for a.e. $x,y \in \Omega$.
\end{itemize}
Notice that if $K \equiv 1$ on $[0,T] \times \Omega \times \Omega$ the operator $\mathcal{B}^{s,t}_\Omega$ reduces to the usual regional fractional Laplacian $(-\Delta)^s_\Omega$.

\noindent For every $u \in L^2(\Omega)$ it is possible to associate to the operator $\mathcal{B}^{s,t}_\Omega$ the following energy form with effective domain the space $[0,T] \times H^s(\Omega)$:
\[
\mathbf{a}(t,u)= \left\{
\begin{array}{ll}
\displaystyle
\frac{s2^{2s}\Gamma\left(\frac{d+2s}{2}\right)}{2\pi^{\frac{d}{2}} \Gamma(1-s)}
\displaystyle\lim_{\varepsilon \to 0^+}
\int_{\Omega \times \Omega} 
K(t,x,y)\frac{|u(x)-u(y)|^2}{|x-y|^{d+2s}}\,dx\,dy \\[1.2ex]
\quad
+ \displaystyle\int_{\partial\Omega} b(t,x)\, |u\lfloor_{\partial\Omega}|^2
+ \left\langle \Theta^t_\alpha(u\lfloor_{\partial\Omega}),\, u\lfloor_{\partial\Omega} \right\rangle,
& u \in H^s(\Omega), \\[1ex]
+\infty, & u \in L^2(\Omega) \setminus H^s(\Omega),
\end{array}
\right.
\]
where $\alpha=s-\frac{1}{2}$, $b:(0,T) \times \partial\Omega \to \mathbb{R}$ is a map such that
\begin{itemize}
    \item[(b1)] $b \in L^\infty([0,T]\times \partial\Omega)$;
    \item[(b2)] $\displaystyle\inf b(t,x) > b_0 > 0$ for every $(t,x) \in [0,T] \times \Omega$;
    \item[(b3)] there exists $\theta \in (\frac{1}{2},1)$ and $c > 0$ such that $|b(t,x)-b(s,x)| \leq c |t-s|^\theta$ for every $x,y \in \partial \Omega$;
\end{itemize}
the operator $\Theta^t_\alpha:H^\alpha(\Omega)\to (H^\alpha(\Omega))^*$ is defined as 
\[
\langle {\Theta}^{t}_\alpha(u), v \rangle=\displaystyle\int_{\partial\Omega \times \partial\Omega} \zeta(t,x,y)\frac{u(t,x)-u(t,y)}{|x-y|^{n+2s}}\,dy, \quad u(t,\cdot) \in H^s(\Omega),
\]
and where $\zeta:[0,T] \times \partial\Omega \times \partial\Omega \to \mathbb{R}$ is a measurable map such that
\begin{itemize}
    \item[(z1)] for every $t \in [0,T]$, $\zeta(t,\cdot,\cdot)$ is symmetric;
    \item[(z2)] there exist two constants $\zeta_1, \zeta_2 > 0$ such that $\zeta_1 \leq \zeta(t,x,y) \leq \zeta_2$ for every $t \in [0,T]$, and $x,y \in \Omega$;
    \item[(z3)] there exists $\theta \in (\frac{1}{2},1)$ and $C > 0$ such that $|\zeta(t,x,y)-\zeta(s,x,y)| \leq C |t-s|^\theta$ for a.e. $x,y \in \Omega$.
\end{itemize}

\noindent According to Theorem 3.4 in \cite{CreoLancia2024} for every $u,v \in H^s(\Omega)$ and for every $t \in [0,T]$ the corresponding bilinear form
\[
\mathbf{a}(t,u,v)=\displaystyle\frac{s2^{2s}\Gamma\left(\frac{d+2s}{2}\right)}{2\pi^{\frac{d}{2}} \Gamma(1-s)} \displaystyle\lim_{\varepsilon \to 0^+}\int_{\Omega \times \Omega} K(t,x,y)\frac{(u(x)-u(y))(v(x)-v(y))}{|x-y|^{n-1+\alpha}}\,dx\,dy,
\]
is closed and symmetric on $L^2(\Omega).$ Then, there exists a unique selfadjoint non-positive operator $A(t)$ on $L^2(\Omega)$ such that
\[
\mathbf{a}(t,u,v)=\langle -A(t)u,v \rangle_{L^2(\Omega)} \quad \mbox{for every} \; u \in D(A(t)), v \in H^s(\Omega),
\]
where $D(A(t))\subset H^s(\Omega)$ is the domain of $A(t)$ and it is dense in $L^2(\Omega)$. 

\noindent Moreover, by Propositions 3.1 and 3.5 in \cite{CreoLancia2024} we have that
\begin{itemize}
    \item[(C1)] there exists $\beta > 0$ such that $\mathbf{a}(t,u,u)\geq \beta \|u\|^2_{H^s(\Omega)}$;
    \item[(C2)] there exists a constant $C>0$ and $\theta\in(\frac{1}{2},1)$
    $$
    |\mathbf{a}(t,u,v)-\mathbf{a}(s,u,v)|\leq C |t-s|^\theta \|u\|_{H^s(\Omega)} \|v\|_{H^s(\Omega)}.
    $$
\end{itemize}
Since $\theta > \frac{1}{2}$ we have that $\mathbf{a}$ satisfies the condition \eqref{cond} and so by Theorem 2 in \cite{Ouhabaz15} $A(t)$ satisfies the maximal \( p \)-regularity, for $p=2$. 

\paragraph{Construction of the evolution family $\{E(t,\tau)\}$ and its properties.}

By Theorem~3.8 in \cite{CreoLancia2024}, for every $t \in [0,T]$ the operator $A(t):D(A(t)) \to L^2(\Omega)$ generates a unique evolution family $\{E(t,\tau)\}_{0 \leq \tau \leq t \leq T} \subset \mathcal{L}(L^2(\Omega))$.

\noindent To establish the compactness of the evolution operators, we note that Theorem~4.4 in \cite{CreoLancia2024} yields, for any $t > \tau$ and $u_0 \in L^2(\Omega)$, the regularization property
\[
E(t,\tau)u_0 \in H^s(\Omega).
\]
Since the embedding $H^s(\Omega) \hookrightarrow L^2(\Omega)$ is compact (see \cite[Lemma~6.11]{PalatucciSavinValdinoci2013}), it follows that $E(t,\tau)$ is a compact operator on $L^2(\Omega)$ for all $t > \tau$.

\noindent Furthermore, Theorem~4.2 in \cite{CreoLancia2024} ensures that the evolution family admits a consistent extension to $L^p(\Omega)$ for every $p \in (1,+\infty)$. In particular, for each fixed $p \in (1,+\infty)$ we have $\{E(t,\tau)\} \subset \mathcal{L}(L^p(\Omega))$ and
\[
E_p(t,\tau)x = E(t,\tau)x \quad \text{for all } x \in L^p(\Omega) \cap L^2(\Omega).
\]
Moreover, for every $\tau \geq 0$ the mapping $t \mapsto E_p(t,\tau)$ is strongly continuous from $(\tau,+\infty)$ into $\mathcal{L}(L^p(\Omega))$, the contractivity estimate
\[
\|E(t,\tau)\|_{\mathcal{L}(L^p(\Omega))} \leq 1
\]
holds for all $t \geq \tau$ and $p \geq 1$, and the family is positivity preserving. Consequently, the evolution family $\{E(t,\tau)\}_{0 \leq \tau \leq t \leq T}$ satisfies condition~$(E1)$.

\noindent Condition~$(E2)$ follows from Theorem~4.3 in \cite{CreoLancia2024}, with
\[
c(\tau) = C_0 \, \tau^{-\frac{d-1}{2s+1}} \in L^1([0,T]),
\]
provided that $2 \leq d < 2s + 2$, for some constant $C_0 > 0$.

\noindent Therefore, by choosing $X = L^p(\Omega)$ and $Y = L^q(\Omega)$ for some $1 \leq q < p < +\infty$, both conditions~$(E1)$ and~$(E2)$ are satisfied.

\subsection{Nonlinearities}
\label{nonlinearities}
Here we present four examples of nonlinearities satisfying conditions $(f1)$, $(f2)$, $(f3)$, $(f4)$, or $(f4')$ considering as $X$ and $Y$ suitable Lebesgue's spaces $L^p(\Omega)$, $p \geq 1$, with $\Omega \subset \mathbb{R}^d$, $d \geq 1$, a bounded domain. We emphasize that the last two examples are of particular importance for applications, as they arise from logistic and Nagumo-type differential problems.

\subsubsection{Example 1}

\noindent As a first example, we consider the nonlinear term
\[
f:L^p(\Omega)\to L^q(\Omega),
\qquad
f(t,u)(x)=-|u(x)|^{k-1}u(x),
\qquad x\in\Omega,
\]
with $1<k<p<\infty$ and $q=p/k$.
We take
\[
X=L^p(\Omega),\qquad Y=L^{p/k}(\Omega).
\]
Since
\[
|f(t,u)(x)|=|u(x)|^k=|u(x)|^{p/q}
\qquad\text{for a.e. }x\in\Omega,
\]
Theorem \ref{thm:caratheodory} implies that
$f(t,\cdot):X\to Y$ is well defined and continuous.

Let $p'=p/(p-1)$.
The duality map $j_X:X\to X^*=L^{p'}(\Omega)$ is given by
\[
j_X(u)=\|u\|_p^{2-p}|u|^{p-2}u
\]
whenever $u\neq 0$ and $j_X(0)=0$.
This map is bijective, and both $j_X$ and $j_X^{-1}$
are uniformly continuous on bounded sets.
Moreover,
\[
\|j_X(u)\|_{X^*}=\|u\|_X,
\qquad
\|j_X^{-1}(\xi)\|_X=\|\xi\|_{X^*}.
\]

For $n$ sufficiently large that $2/n\leq T$, define
\[
w_n(u):=
j_X^{-1}\left(
E\left(\frac2n,\frac1n\right)^*j_X(u)
\right)
\]
and
\[
f_n(t,u):=
E\left(\frac2n,\frac1n\right)f(t,w_n(u)).
\]
Here $E(2/n,1/n)^*:X^*\to X^*$ denotes the adjoint
of the restriction of $E(2/n,1/n)$ to $X$.

Fix $n\in \mathbb N.$ For every $y\in Y$ and $0<h<1/n$, the evolution property
gives
\[
E\left(\frac2n,\frac1n\right)y
=
E\left(\frac2n,\frac1n+h\right)
E\left(\frac1n+h,\frac1n\right)y.
\]
By $(E1)$, the vector
$E(1/n+h,1/n)y$ belongs to $X$.
We can therefore apply contractivity on $X$ to obtain
\[
\left\|E\left(\frac2n,\frac1n\right)y\right\|_X
\leq
\left\|E\left(\frac1n+h,\frac1n\right)y\right\|_X.
\]
Integrating with respect to $h$ and using $(E2)$ yields
\begin{align*}
\left\|E\left(\frac2n,\frac1n\right)y\right\|_X
&=
n\int_0^{1/n}
\left\|E\left(\frac2n,\frac1n\right)y\right\|_X\,dh\\
&\leq
n\int_0^{1/n}
\left\|E\left(\frac1n+h,\frac1n\right)y\right\|_X\,dh\\
&\leq
n\|y\|_Y\int_0^{1/n}c(h)\,dh.
\end{align*}
Since $c\in L^r(0,T)\subset L^1(0,T)$, it follows that
$E(2/n,1/n):Y\to X$ is bounded, with
\[
K_n:=
\left\|E\left(\frac2n,\frac1n\right)\right\|_{\mathcal L(Y,X)}
\leq n\int_0^{1/n}c(h)\,dh<\infty.
\]

The restriction of $E(2/n,1/n)$ to $X$ is a bounded
operator on $X$, whose adjoint acts from $X^*$ into $X^*$.
For $\xi\in X^*$ and $z\in X$, the adjoint identity gives
\begin{align*}
\left|
\left\langle
z,E\left(\frac2n,\frac1n\right)^*\xi
\right\rangle_{X,X^*}
\right|
&=
\left|
\left\langle
E\left(\frac2n,\frac1n\right)z,\xi
\right\rangle_{X,X^*}
\right|\\
&\leq
\left\|E\left(\frac2n,\frac1n\right)z\right\|_X
\|\xi\|_{X^*}\\
&\leq
K_n\|z\|_Y\|\xi\|_{X^*}.
\end{align*}
Thus the linear functional $E(2/n,1/n)^*\xi$ is bounded with respect to the $Y$-norm.
Since $X=L^p(\Omega)$ is dense in $Y=L^{p/k}(\Omega)$,
it extends uniquely to a bounded linear functional on $Y$,
and its extension satisfies
\[
\left\|
E\left(\frac2n,\frac1n\right)^*\xi
\right\|_{Y^*}
\leq K_n\|\xi\|_{X^*}.
\]

The continuous and dense inclusion $X\hookrightarrow Y$
identifies $Y^*$ with a subspace of $X^*$ by restriction.
Under this identification, the adjoint of
$E(2/n,1/n):Y\to X$ agrees with the adjoint of its
restriction to $X$.
We may therefore use the same notation and write
\[
E\left(\frac2n,\frac1n\right)^*:X^*\to Y^*.
\]

Since $E(2/n,1/n)$ is contractive on $X$, its adjoint
is contractive on $X^*$.
Consequently,
\[
\|w_n(u)\|_X
=
\left\|
E\left(\frac2n,\frac1n\right)^*j_X(u)
\right\|_{X^*}
\leq\|u\|_X.
\]

The maps $f_n$ are independent of $t$, and hence
$f_n(\cdot,u)$ is strongly measurable for every $u\in X$.
Continuity of $j_X$, $j_X^{-1}$ and $f(t,\cdot)$,
together with boundedness of $E(2/n,1/n):Y\to X$,
also gives continuity of $f_n(t,\cdot):X\to X$.
We now verify $(a1)$, $(a2)$ and $(a3)$.

\begin{itemize}
\item[$(a1)$]
Strong continuity of the evolution family on $Y$
and the uniform boundedness principle give
\[
M_Y:=
\sup_{\substack{n\in\mathbb N\\2/n\leq T}}
\left\|E\left(\frac2n,\frac1n\right)\right\|_{\mathcal L(Y)}
<\infty.
\]
Since
\[
\|f(t,w)\|_Y=\|w\|_p^k,
\]
for $\|u\|_p\leq\rho$ we obtain
\[
\|f_n(t,u)\|_Y
\leq M_Y\|w_n(u)\|_p^k
\leq M_Y\rho^k
\]
and
\[
\|f_n(t,u)\|_X
\leq K_n\|w_n(u)\|_p^k
\leq K_n\rho^k.
\]
Thus $(a1)$ holds with
\[
\nu_\rho(t):=M_Y\rho^k,
\qquad
\nu_{n,\rho}(t):=K_n\rho^k.
\]

\item[$(a2)$]
We first prove strong convergence of the adjoints on $X^*$.
For every fixed $\xi\in X^*$ and every $v\in X$,
\[
\left\langle
E\left(\frac2n,\frac1n\right)^*\xi-\xi,v
\right\rangle
=
\left\langle
\xi,E\left(\frac2n,\frac1n\right)v-v
\right\rangle
\longrightarrow0.
\]
Thus
\[
E\left(\frac2n,\frac1n\right)^*\xi
\rightharpoonup^*\xi
\qquad\text{in }X^*.
\]
Since $X$ is reflexive, the weak and weak$^*$ topologies
on $X^*$ coincide. Hence
\[
E\left(\frac2n,\frac1n\right)^*\xi
\rightharpoonup\xi
\qquad\text{in }X^*.
\]
Contractivity and weak lower semicontinuity of the norm imply
\[
\left\|
E\left(\frac2n,\frac1n\right)^*\xi
\right\|_{X^*}
\longrightarrow\|\xi\|_{X^*}.
\]
As $X^*=L^{p'}(\Omega)$ is uniformly convex, the weak convergence together with the convergence of the norms imply the norm convergence, that is
\[
E\left(\frac2n,\frac1n\right)^*\xi
\longrightarrow\xi
\qquad\text{in }X^*.
\]
By continuity of $j_X^{-1}$,
\[
w_n(u)\longrightarrow u
\qquad\text{in }X
\]
for every $u\in X$.

Therefore,
\begin{align*}
\|f_n(t,u)-f(t,u)\|_Y
&\leq
M_Y\|f(t,w_n(u))-f(t,u)\|_Y\\
&\quad+
\left\|
\left(E\left(\frac2n,\frac1n\right)-I\right)f(t,u)
\right\|_Y
\longrightarrow0.
\end{align*}

We next prove equicontinuity.
For $\|u\|_p,\|v\|_p\leq\rho$, contractivity gives
\[
\left\|
E\left(\frac2n,\frac1n\right)^*
\bigl(j_X(u)-j_X(v)\bigr)
\right\|_{X^*}
\leq\|j_X(u)-j_X(v)\|_{X^*}.
\]
Since $j_X$ and $j_X^{-1}$ are uniformly continuous
on bounded sets, the family $\{w_n\}$ is equicontinuous
on every bounded subset of $X$.

Moreover, the scalar inequality
\[
\bigl||a|^{k-1}a-|b|^{k-1}b\bigr|
\leq
k\bigl(|a|^{k-1}+|b|^{k-1}\bigr)|a-b|
\]
and H\"older's inequality yield
\[
\|f(t,a)-f(t,b)\|_{p/k}
\leq
k\bigl(\|a\|_p^{k-1}+\|b\|_p^{k-1}\bigr)\|a-b\|_p.
\]
Consequently,
\begin{align*}
\|f_n(t,u)-f_n(t,v)\|_Y
&\leq
M_Y\|f(t,w_n(u))-f(t,w_n(v))\|_Y\\
&\leq
2kM_Y\rho^{k-1}\|w_n(u)-w_n(v)\|_p.
\end{align*}
Thus $\{f_n(t,\cdot)\}$ is equicontinuous from $X$ into $Y$,
and $(a2)$ holds with limit map $f$.

\item[$(a3)$]
By the definition of $w_n(u)$ and of the adjoint,
\begin{align*}
\dualpair{f_n(t,u)}{j_X(u)}
&=
\left\langle
f(t,w_n(u)),
E\left(\frac2n,\frac1n\right)^*j_X(u)
\right\rangle_{Y,Y^*}\\
&=
\left\langle
f(t,w_n(u)),j_X(w_n(u))
\right\rangle_{Y,Y^*}.
\end{align*}
This gives
\[
\dualpair{f_n(t,u)}{j_X(u)}
=
-\|w_n(u)\|_p^{2-p}
\int_\Omega |w_n(u)(x)|^{p+k-1}\,dx
\leq0.
\]
Hence $(a3)$ holds on every annulus.
\end{itemize}

\noindent Consequently, whenever the evolution family
and the nonlocal map $g$ satisfy the assumptions of
Theorem \ref{thm:nonlocal} with
\[
X=L^p(\Omega),\qquad Y=L^{p/k}(\Omega),
\]
the problem with nonlinearity
\[
f(t,u)=-|u|^{k-1}u,\qquad 1<k<p,
\]
admits a mild solution.
\subsubsection{Example 2}

\noindent As a second example, we consider the nonlinear term
\[
f:L^2(\Omega)\to L^2(\Omega),
\qquad
f(t,u)(x)=|u(x)|^\gamma,
\qquad 0<\gamma<1.
\]
We take $X=Y=L^2(\Omega)$ and verify the assumptions
of Corollary \ref{ex-cor}.

\begin{itemize}
\item[$(f1)$]
For every fixed $u\in X$, the map $f(\cdot,u)$ is
strongly measurable, being independent of $t$.

\item[$(f2)$]
The scalar inequality
\[
\bigl||a|^\gamma-|b|^\gamma\bigr|
\leq|a-b|^\gamma
\qquad(a,b\in\mathbb R)
\]
and H\"older's inequality give
\begin{align*}
\|f(t,u)-f(t,v)\|_2^2
&\leq\int_\Omega|u-v|^{2\gamma}\,dx\\
&\leq
|\Omega|^{1-\gamma}\|u-v\|_2^{2\gamma}.
\end{align*}
Consequently,
\[
\|f(t,u)-f(t,v)\|_2
\leq
|\Omega|^{(1-\gamma)/2}\|u-v\|_2^\gamma.
\]
Thus $f(t,\cdot):X\to X$ is well defined and continuous.

\item[$(f3)$]
Taking $v=0$ in the preceding estimate, we obtain
\[
\|f(t,u)\|_2
\leq|\Omega|^{(1-\gamma)/2}\|u\|_2^\gamma.
\]
Hence, whenever $\|u\|_2\leq\rho$,
\[
\|f(t,u)\|_2
\leq|\Omega|^{(1-\gamma)/2}\rho^\gamma
=:\nu_\rho(t).
\]
Since $\nu_\rho$ is constant in $t$, it belongs to
$L^{r'}(0,T)$.

\item[$(f4')$]
Fix $\lambda>0$.
Since $j_X(v)=v$, we have
\begin{align*}
&\dualpair{
e^{-\lambda t}E\left(\frac2n,\frac1n\right)
f(t,e^{\lambda t}v)-\lambda v
}{j_X(v)}\\
&\quad=
e^{-\lambda(1-\gamma)t}
\left\langle
E\left(\frac2n,\frac1n\right)|v|^\gamma,v
\right\rangle_{L^2}
-\lambda\|v\|_2^2\\
&\quad\leq
e^{-\lambda(1-\gamma)t}
\left\|E\left(\frac2n,\frac1n\right)|v|^\gamma\right\|_2
\|v\|_2-\lambda\|v\|_2^2\\
&\quad\leq
\||v|^\gamma\|_2\|v\|_2-\lambda\|v\|_2^2\\
&\quad\leq
|\Omega|^{(1-\gamma)/2}\|v\|_2^{\gamma+1}
-\lambda\|v\|_2^2,
\end{align*}
where we used contractivity and
$e^{-\lambda(1-\gamma)t}\leq1$.
Therefore, setting
\[
r_0:=
\left(
\frac{|\Omega|^{(1-\gamma)/2}}{\lambda}
\right)^{1/(1-\gamma)},
\]
we obtain
\[
\dualpair{
e^{-\lambda t}E\left(\frac2n,\frac1n\right)
f(t,e^{\lambda t}v)-\lambda v
}{j_X(v)}
\leq0
\qquad\text{whenever }\|v\|_2>r_0.
\]

Thus $(f4')$ is satisfied with any $R_0>r_0$.
\end{itemize}

\noindent Consequently, if $g$ satisfies $(g1)$ and
\[
\sup_{v\in B_R}\|g(e^{\lambda\cdot}v)\|_2\leq R
\qquad
\text{for every }R\in(r_0,R_0),
\]
Corollary \ref{ex-cor} gives a mild solution
$u\in C([0,T];L^2(\Omega))$ of \eqref{main-prob}, with
\[
\sup_{t\in[0,T]}e^{-\lambda t}\|u(t)\|_2\leq R.
\]

\subsubsection{Example 3}

\noindent As a third example, we consider the Nagumo
nonlinearity
\[
f:L^p(\Omega)\to L^q(\Omega),
\qquad
f(t,u)(x)=u(x)(1-u(x))(u(x)-\alpha),
\]
with $0<\alpha<1$, $p\geq6$ and $q=p/3$.
We take
\[
X=L^p(\Omega),\qquad Y=L^{p/3}(\Omega).
\]
Since
\[
|f(t,u)(x)|
\leq
|u(x)|^3+(1+\alpha)|u(x)|^2+\alpha|u(x)|,
\]
Theorem \ref{thm:caratheodory} implies that
$f(t,\cdot):X\to Y$ is well defined and continuous.

We construct the approximating maps using the evolution
operators and their adjoints, as in Example 1.
For $n$ sufficiently large that $2/n\leq T$, set
\[
w_n(u):=
j_X^{-1}\left(
E\left(\frac2n,\frac1n\right)^*j_X(u)
\right).
\]
As proved in Example 1,
\[
\|w_n(u)\|_p\leq\|u\|_p,
\qquad
w_n(u)\longrightarrow u
\quad\text{in }X,
\]
and the family $\{w_n\}$ is equicontinuous on bounded
subsets of $X$.
Moreover,
\[
j_X(w_n(u))
=
E\left(\frac2n,\frac1n\right)^*j_X(u)
\in Y^*.
\]

To preserve the norm of the argument of $f$, define
\[
\theta_n(u):=
\begin{cases}
\dfrac{\|w_n(u)\|_p}{\|u\|_p},&u\neq0,\\[6pt]
0,&u=0,
\end{cases}
\qquad
z_n(u):=
\begin{cases}
\dfrac{w_n(u)}{\theta_n(u)},&\theta_n(u)>0,\\[6pt]
0,&\theta_n(u)=0.
\end{cases}
\]
Then
\[
0\leq\theta_n(u)\leq1,
\qquad
\|z_n(u)\|_p\leq\|u\|_p,
\]
with equality in the second relation whenever
$\theta_n(u)>0$.
We define
\[
f_n(t,u):=
\theta_n(u)E\left(\frac2n,\frac1n\right)f(t,z_n(u))
\]

and  set
\[
B_\rho:=
\rho^3+(1+\alpha)|\Omega|^{1/p}\rho^2
+\alpha|\Omega|^{2/p}\rho.
\]
By H\"older's inequality,
\[
\|f(t,z)\|_Y\leq B_\rho
\qquad\text{whenever }\|z\|_p\leq\rho.
\]
Recall also that
\[
K_n:=
\left\|E\left(\frac2n,\frac1n\right)\right\|_{\mathcal L(Y,X)}
<\infty,
\qquad
M_Y:=
\sup_{\substack{n\in\mathbb N\\2/n\leq T}}
\left\|E\left(\frac2n,\frac1n\right)\right\|_{\mathcal L(Y)}
<\infty.
\]

The maps $f_n$ are independent of $t$, and hence
$f_n(\cdot,u)$ is strongly measurable for every $u\in X$.
We first verify continuity of $f_n(t,\cdot):X\to X$,
with $n$ fixed.
At a point $u\neq0$ with $w_n(u)\neq0$, this follows
from continuity of the maps in its definition.

If $u\neq0$, $w_n(u)=0$ and $u_j\to u$ in $X$, then
\[
\theta_n(u_j)\longrightarrow0.
\]
Choosing $\rho$ such that $\|u_j\|_p\leq\rho$, we obtain
\[
\|f_n(t,u_j)\|_X
\leq
\theta_n(u_j)K_nB_\rho
\longrightarrow0
=
\|f_n(t,u)\|_X.
\]
At $u=0$, the estimate
\[
\|f_n(t,u)\|_X\leq K_nB_{\|u\|_p}
\]
gives continuity, since $B_\rho\to0$ as $\rho\downarrow0$.
Thus $f_n(t,\cdot):X\to X$ is continuous.
We now verify $(a1)$, $(a2)$ and $(a3)$.

\begin{itemize}
\item[$(a1)$]
For $\|u\|_p\leq\rho$, we have
$\|z_n(u)\|_p\leq\rho$ and $\theta_n(u)\leq1$.
Therefore,
\[
\|f_n(t,u)\|_Y
\leq M_YB_\rho,
\qquad
\|f_n(t,u)\|_X
\leq K_nB_\rho.
\]
Hence $(a1)$ holds with
\[
\nu_\rho(t):=M_YB_\rho,
\qquad
\nu_{n,\rho}(t):=K_nB_\rho.
\]

\item[$(a2)$]
For every fixed $u\neq0$, the convergence
$w_n(u)\to u$ in $X$ gives
\[
\theta_n(u)\longrightarrow1,
\qquad
z_n(u)\longrightarrow u
\quad\text{in }X.
\]
Consequently,
\begin{align*}
\|f_n(t,u)-f(t,u)\|_Y
&\leq
M_Y\|f(t,z_n(u))-f(t,u)\|_Y\\
&\quad+
\left\|
\left(E\left(\frac2n,\frac1n\right)-I\right)f(t,u)
\right\|_Y\\
&\quad+
|\theta_n(u)-1|\|f(t,u)\|_Y
\longrightarrow0.
\end{align*}
Here we used $\theta_n(u)\leq1$, continuity of
$f(t,\cdot):X\to Y$ and strong continuity on $Y$.
For $u=0$, the convergence is immediate.

We next prove equicontinuity.
For $\|a\|_p,\|b\|_p\leq\rho$, H\"older's inequality gives
\[
\|f(t,a)-f(t,b)\|_Y
\leq L_\rho\|a-b\|_p,
\]
where
\[
L_\rho:=
3\rho^2+2(1+\alpha)|\Omega|^{1/p}\rho
+\alpha|\Omega|^{2/p}.
\]

Fix $u\neq0$.
Since $w_n(u)\to u$, for all sufficiently large $n$,
\[
\|w_n(u)\|_p\geq\frac12\|u\|_p.
\]
By equicontinuity of $\{w_n\}$, there exists a neighbourhood
of $u$ on which
\[
\|w_n(v)\|_p\geq\frac14\|u\|_p
\]
for all these indices.
On this neighbourhood, the denominators in the definitions
of $\theta_n(v)$ and $z_n(v)$ are bounded away from zero.
Thus the families $\{\theta_n\}$ and $\{z_n\}$,
restricted to these indices, are equicontinuous at $u$.

For $v$ in this neighbourhood, choose $\rho$ such that
$\|u\|_p,\|v\|_p\leq\rho$.
Then
\begin{align*}
\|f_n(t,v)-f_n(t,u)\|_Y
&\leq
M_YB_\rho|\theta_n(v)-\theta_n(u)|\\
&\quad+
M_YL_\rho\|z_n(v)-z_n(u)\|_p.
\end{align*}
This proves equicontinuity at $u$ for all sufficiently
large $n$.
The remaining indices form a finite family of continuous
maps, so equicontinuity holds for the whole family.

At the origin,
\[
\sup_n\|f_n(t,v)-f_n(t,0)\|_Y
\leq M_YB_{\|v\|_p}
\longrightarrow0
\qquad(\|v\|_p\to0).
\]
Hence $\{f_n(t,\cdot)\}$ is equicontinuous from $X$ into $Y$,
and $(a2)$ holds with limit map $f$.

\item[$(a3)$]
If $\theta_n(u)=0$, then $f_n(t,u)=0$.
Suppose therefore that $\theta_n(u)>0$.
Since the normalized duality map is homogeneous of degree one,
\[
j_X(w_n(u))=\theta_n(u)j_X(z_n(u)).
\]
In particular, $j_X(z_n(u))\in Y^*$.
By the adjoint identity,
\begin{align*}
\dualpair{f_n(t,u)}{j_X(u)}
&=
\theta_n(u)
\left\langle
f(t,z_n(u)),
E\left(\frac2n,\frac1n\right)^*j_X(u)
\right\rangle_{Y,Y^*}\\
&=
\theta_n(u)
\left\langle
f(t,z_n(u)),j_X(w_n(u))
\right\rangle_{Y,Y^*}\\
&=
\theta_n(u)^2
\left\langle
f(t,z_n(u)),j_X(z_n(u))
\right\rangle_{Y,Y^*}.
\end{align*}

For every $a\in\mathbb R$,
\[
-a^2+(1+\alpha)a-\alpha
\leq
-\frac12a^2+\frac12(1+\alpha^2).
\]
Therefore, writing $z=z_n(u)$, we obtain
\begin{align*}
\left\langle f(t,z),j_X(z)\right\rangle_{Y,Y^*}
&=
\|z\|_p^{2-p}
\int_\Omega
|z|^p\bigl(-z^2+(1+\alpha)z-\alpha\bigr)\,dx\\
&\leq
-\frac12\|z\|_p^{2-p}\int_\Omega|z|^{p+2}\,dx
+\frac12(1+\alpha^2)\|z\|_p^2\\
&\leq
-\frac12|\Omega|^{-2/p}\|z\|_p^4
+\frac12(1+\alpha^2)\|z\|_p^2.
\end{align*}
The integrals are finite because
$f(t,z)\in Y$ and $j_X(z)\in Y^*$.
The last inequality follows from
\[
\int_\Omega|z|^{p+2}\,dx
\geq
|\Omega|^{-2/p}\|z\|_p^{p+2}.
\]

Since $\|z_n(u)\|_p=\|u\|_p$ whenever $\theta_n(u)>0$,
we conclude that
\[
\dualpair{f_n(t,u)}{j_X(u)}
\leq
\frac{\theta_n(u)^2}{2}\|u\|_p^2
\left(
1+\alpha^2-|\Omega|^{-2/p}\|u\|_p^2
\right).
\]
Thus $(a3)$ holds with
\[
r_0:=\sqrt{1+\alpha^2}\,|\Omega|^{1/p}
\]
and any $R_0>r_0$.
\end{itemize}

\noindent Consequently, whenever the evolution family
and the nonlocal map $g$ satisfy the assumptions of
Theorem \ref{thm:nonlocal} with
\[
X=L^p(\Omega),\qquad Y=L^{p/3}(\Omega),
\]
and the above $r_0,R_0$, the problem with nonlinearity
\[
f(t,u)=u(1-u)(u-\alpha)
\]
admits a mild solution.
\subsubsection{Example 4} Finally, for a domain $\Omega$ containing $0,$ we consider the logistic type nonlinearity $f:L^p(\Omega) \to L^1(\Omega),$ for $p\in (1,+\infty),$ 
defined by
\[
f(u)(x):=-|u(x)|^{p-1}u(x)
-\frac{u(x)}{|x|^{2\alpha}+|u(x)|^p},
\]
where
\[
\frac{d}{2(p-1)}
\leq\alpha<
\frac{dp}{2(p-1)}.
\]

\noindent We first observe that it is well-defined. To this end, note that for every $x\neq 0$,
\[
\sup_{\xi\in\mathbb R}
\frac{|\xi|}{|x|^{2\alpha}+|\xi|^p}
=
\frac{(p-1)^{(p-1)/p}}{p}
|x|^{-\frac{2\alpha(p-1)}{p}}.
\]

Consequently, fixing 
\[
C_p:=\frac{(p-1)^{(p-1)/p}}{p},
\]
we have
\[
|f(u)(x)|
\leq |u(x)|^p+
C_p|x|^{-\frac{2\alpha(p-1)}{p}}.
\]
Since
\[
\frac{2\alpha(p-1)}{p}<d,
\]
the function
\[
h(x):=C_p|x|^{-\frac{2\alpha(p-1)}{p}}
\]
belongs to $L^1(\Omega)$. Hence $f$ is well-defined. More precisely,
\[
\|f(u)\|_1\leq \|u\|_p^p+\|h\|_1.
\]

We observe that $f$ is also continuous. Indeed, let 
$\{u_k\}\subset L^p(\Omega)$ be such that 
$u_k\to u$ in $L^p(\Omega)$. By passing to a 
subsequence, we may assume that $u_k(x)\to u(x)$ 
for a.e. $x\in\Omega$. 

By the continuity of the Nemytskii operator associated
with $\xi\mapsto|\xi|^{p-1}\xi$, we have
\[
|u_k|^{p-1}u_k\to |u|^{p-1}u
\quad\text{in }L^1(\Omega).
\]
Moreover, for a.e. $x\in\Omega$, we have
\[
\frac{u_k(x)}{|x|^{2\alpha}+|u_k(x)|^p}
\to
\frac{u(x)}{|x|^{2\alpha}+|u(x)|^p}.
\]
Since
\[
\left|
\frac{u_k(x)}{|x|^{2\alpha}+|u_k(x)|^p}
-
\frac{u(x)}{|x|^{2\alpha}+|u(x)|^p}
\right|
\leq 2h(x),
\]
with $h\in L^1(\Omega)$, by the dominated convergence
theorem we obtain
\[
\int_\Omega
\left|
\frac{u_k(x)}{|x|^{2\alpha}+|u_k(x)|^p}
-
\frac{u(x)}{|x|^{2\alpha}+|u(x)|^p}
\right|\,dx\to 0.
\]
Applying the same reasoning to any subsequence
of $\{u_k\}$, we conclude that the whole sequence
$\{f(u_k)\}$ converges to $f(u)$ in $L^1(\Omega)$.

\noindent Now we define the sequence of approximants. 
For every $n\in\mathbb N$ sufficiently large, set
\[
E_n:=E\left(\frac2n,\frac1n\right).
\]
Let $p'=p/(p-1)$ and denote by
\[
J_p(u):=|u|^{p-2}u
\]
the duality mapping from $L^p(\Omega)$
into $L^{p'}(\Omega)$.

By assumption $(E2)$, $E_n$ is a bounded linear
operator from $L^1(\Omega)$ into $L^p(\Omega)$.
Reasoning as before, its adjoint satisfies
\[
E_n^*:L^{p'}(\Omega)\longrightarrow L^\infty(\Omega)
\]
and
\[
\|E_n^*w\|_\infty
\leq c(1/n)\|w\|_{p'}
\qquad\text{for every }w\in L^{p'}(\Omega).
\]
For every $u\in L^p(\Omega)$, define
\[
v_n(u):=J_p^{-1}\big(E_n^*J_p(u)\big)
\]
and
\[
f_n(u):=E_nf(v_n(u)).
\]
We now verify the assumptions $(a1)-(a3).$\\
\begin{itemize}
\item[$(a1)$] 
Let $u\in L^p(\Omega)$ and set $v_n(u):= J_p^{-1}\big(E_n^*J_p(u)\big)$. By the contractivity of $E_n$ in $L^p(\Omega)$,
\[
\begin{aligned}
\|v_n(u)\|_p^{p-1}
&=\|J_p(v_n(u))\|_{p'}\\
&=\|E_n^*J_p(u)\|_{p'}\\
&\leq\|J_p(u)\|_{p'}\\
&=\|u\|_p^{p-1}.
\end{aligned}
\]
Moreover, by $(E2)$,
\begin{equation}\label{eq:vnu}
\|v_n(u)\|_\infty^{p-1}
\leq c(1/n)\|u\|_p^{p-1}.
\end{equation}
In particular,
\[
\|v_n(u)\|_p\leq\|u\|_p,
\qquad
\|v_n(u)\|_1
\leq c(1/n)^{1/(p-1)}|\Omega| \|u\|_p .
\] 
\item[$(a2)$]
We first show that
\[
E_n^*w\longrightarrow w
\quad\text{in }L^{p'}(\Omega)
\]
for every $w\in L^{p'}(\Omega)$.

Indeed, by the strong continuity of the evolution
family in $L^p(\Omega)$,
\[
E_n^*w\rightharpoonup w
\quad\text{in }L^{p'}(\Omega).
\]
Furthermore, by contractivity and weak lower
semicontinuity of the norm,
\[
\|w\|_{p'}
\leq\liminf_{n\to+\infty}\|E_n^*w\|_{p'}
\leq\limsup_{n\to+\infty}\|E_n^*w\|_{p'}
\leq\|w\|_{p'}.
\]
Since $L^{p'}(\Omega)$ is uniformly convex,
the desired strong convergence follows.

Now, let $\{u_n\}\subset L^p(\Omega)$ be such that
$u_n\to u$ in $L^p(\Omega)$. By the continuity of $J_p$,
\[
\begin{aligned}
&\|E_n^*J_p(u_n)-J_p(u)\|_{p'}\\
&\quad\leq
\|J_p(u_n)-J_p(u)\|_{p'}
+\|E_n^*J_p(u)-J_p(u)\|_{p'}
\longrightarrow0.
\end{aligned}
\]
By the continuity of $J_p^{-1}$, we deduce that
\[
v_n(u_n)\longrightarrow u
\quad\text{in }L^p(\Omega).
\]
Consequently, by the continuity of $f:L^p(\Omega) \to L^1(\Omega)$,
\[
f(v_n(u_n))\longrightarrow f(u)
\quad\text{in }L^1(\Omega).
\]
Finally, exploiting the contractivity of the evolution family and the strong
continuity of the evolution family in $Y$, we obtain
\[
\begin{aligned}
\|f_n(u_n)-f(u)\|_1
&\leq
\|E_n(f(v_n(u_n))-f(u))\|_1\\
&\quad+\|E_nf(u)-f(u)\|_1\\
&\leq
\|f(v_n(u_n))-f(u)\|_1\\
&\quad+\|E_nf(u)-f(u)\|_1
\longrightarrow0.
\end{aligned}
\]
\item[$(a3)$] Recall the previous definition of $v_n(u)$, then we have
\[
E_n^*J_p(u)=J_p(v_n(u)).
\]
Therefore,
\[
\begin{aligned}
\langle f_n(u),J_p(u)\rangle_{L^p(\Omega)\times L^{p'}(\Omega)}
&=
  \langle E_nf(v_n(u)),J_p(u)\rangle\\
&=
  \langle f(v_n(u)),E_n^*J_p(u)\rangle\\
&=
  \int_\Omega f(v_n(u))J_p(v_n(u))\,dx\\
&=-
  \int_\Omega |v_n(u)|^{2p-1}\,dx\\
&\quad-
  \int_\Omega
  \frac{|v_n(u)|^p}
  {|x|^{2\alpha}+|v_n(u)|^p}\,dx\\
&\leq0.
\end{aligned}
\]
Notice that both integrals are finite since
$v_n(u)\in L^\infty(\Omega)\cap L^p(\Omega)$. This implies that $(a3)$ is satisfied.
\end{itemize}
We emphasize that the choice of $L^1(\Omega)$ is 
essential in this example. Indeed, for any  choice of $q>1$, 
taking
\[
u(x)=|x|^{-\frac{d}{pq}},
\]
leads to $u\in L^p(\Omega)$, while
\[
|f(u)(x)|\geq |u(x)|^p=|x|^{-\frac{d}{q}}.
\]
Consequently, $f(u)\notin L^q(\Omega)$. Thus, $f$ 
cannot be regarded as a mapping from $L^p(\Omega)$ 
into $L^q(\Omega)$ for any $q>1$. This highlights 
the relevance of allowing the space $Y$ to be 
non-reflexive in the abstract setting of Theorem \ref{thm:nonlocal}.
\subsection{Nonlocal initial conditions}
\label{nonlocal-condition}
In order to obtain a compactness condition at $t=0$, which is required in most fixed point
theorems, a common approach is to assume that the nonlocal initial condition is compact,
condensing, or a contraction; see, for instance, \cite{G-F}, \cite{X}, and \cite{ZL}.
However, nonlocal problems studied under these assumptions do not generally include the periodic problem. When the semigroup generated by the linear part is compact, such assumptions can be relaxed. Indeed, for typical nonlocal initial conditions, such as
periodic or antiperiodic conditions and multipoint conditions, the nonlocal term $g$ is
completely determined on $[\delta,T]$ for some sufficiently small $\delta>0$, and therefore
does not depend on the value at $t=0$. Motivated by this observation, Liang, Liu, and Xiao \cite{LLX} (see also \cite{CL}, \cite{HSA1}, and \cite{XZF}) proposed a general condition for mappings
$g\colon C([0,T];E)\to E$, where $E$ is a Banach space:
\vskip0.1cm
\noindent
\begin{itemize}
\item[$(g^*)$] $g$ is continuous and there exists $\delta\in(0,T)$ such that, for any
$u,v\in C([0,T];E)$ satisfying $u(s)\equiv v(s)$ for all $s\in[\delta,T]$, one has
$g(u)=g(v)$.
\end{itemize}

\noindent Exploiting the compactness of the semigroup associated with the linear part of the
semilinear problem, it was shown in the above-mentioned papers that condition $(g^*)$,
together with the remaining assumptions on the problem,
is sufficient to guarantee the existence of at least one mild solution, in the presence
of periodic or multipoint conditions. Nevertheless, this assumption imposes a rather strong restriction on the behavior of $g$ on a time interval of positive measure near the initial instant. In particular, it is not satisfied
by classical mean-value type conditions such as
\[
u(0,x)=\frac{1}{T}\int_0^T u(t,x)\,dt \quad \text{a.e. on } \Omega.
\]
\noindent To include this important case, Paicu and Vrabie \cite{PaicuVrabie2010} introduced
assumption $(g1)$. This condition is stronger than mere continuity but does not require the compactness of $g$. In particular, it is strictly weaker than $(g^*)$; see
\cite{BenedettiCiani2022}. Existence results for semilinear differential equations with
nonlocal initial conditions satisfying $(g1)$ can be found in
\cite{BenedettiCiani2022}, \cite{BMT}, and \cite{PaicuVrabie2010}. We also refer to \cite{LY} for a
detailed discussion of assumption $(g^*)$ and alternative conditions to both $(g^*)$
and $(g1)$.

\noindent Hypothesis $(g1)$ is sufficiently general to cover nonlocal initial conditions belonging
to several relevant classes of mappings, such as:
\begin{itemize}
\item[1.] {\it periodic/antiperiodic condition}
\begin{equation}
\label{periodic}
u(0,x)=u(T,x) \; / \; u(0,x)=-u(T,x), \quad
\mbox{for a.e.} \quad x \in \Omega\subset \mathbb{R}^d;
\end{equation}
\item[2.] {\it multipoint condition} 
\begin{equation}
\label{multi}
u(0,x)=\displaystyle\sum_{i=1}^m c_i z(u(t_i,x)), \quad
\mbox{for a.e.} \quad x \in \Omega \subset \mathbb{R}^d,
\end{equation}
with $c_i \in \mathbb{R}$, $i=1,\dots,m$, $z:\mathbb{R} \to \mathbb{R}$ and $0 < t_{1}<\cdots<t_{m}\leq T;$
\item[3.] {\it integral type condition}
\begin{equation}
\label{integral}
u(0,x)=\displaystyle\int_{0}^T \ell(t,x,u(t,x))\,dt, \quad
\mbox{for a.e.} \quad x \in \Omega \subset \mathbb{R}^d,
\end{equation}
where $\ell:[0,T] \times \Omega \times \mathbb{R} \to \mathbb{R}$.

\item[4.] {\it classical Cauchy initial condition}
\begin{equation}
\label{cauchy}
u(0,x)=u_0(x), \quad \mbox{for a.e. } x\in\Omega,
\end{equation}
where $u_0\in L^p(\Omega)$ with $\|u_0\|_{L^p(\Omega)}\leq r_0$.

\item[5.] {\it convex combinations of the above initial conditions.}
\end{itemize}
More precisely, let $\Omega \subset \mathbb{R}^d$, $d \geq 1$, be a bounded domain. 
We show
that, for every $1<p<+\infty$, a mapping
$g \colon C([0,T]; L^p(\Omega)) \to L^p(\Omega)$, defined according to each of
the above-mentioned cases, satisfies assumptions $(g1)$ and $(g2)$.

Moreover, for each class of nonlocal conditions,
we provide sufficient assumptions ensuring that
\[
g_\lambda(u):=g(e^{\lambda\cdot}u)
\]
satisfies $(g2)$, where $\lambda>0$ is the parameter
appearing in the exponential transformation.
More precisely, we investigate under which conditions
\[
\sup_{u\in B_R}\|g_\lambda(u)\|_X
=
\sup_{u\in B_R}\|g(e^{\lambda\cdot}u)\|_X
\leq R
\]
for some $R\in(r_0,R_0)$, as required by assumption
$(g2_\lambda)$. Clearly, if $g$ satisfies $(g1)$, then
$g_\lambda$ satisfies $(g1)$ as well. Indeed,
multiplication by $e^{\lambda t}$ preserves both
the boundedness of sequences in $C([0,T];X)$
and their convergence in $C([\delta,T];X)$
for every $\delta\in(0,T)$.

\subsubsection{Periodic/antiperiodic condition}
Let $g:C([0,T];L^p(\Omega)) \to L^p(\Omega)$ be defined as
\[
g(u)(x) = \pm u(T,x), \qquad
\mbox{for a.e. } x \in \Omega.
\]
\noindent Let \( \{u_n\}_{n\in\mathbb{N}} \subset C\big([0,T];L^p(\Omega)\big) \) satisfy
    \[
    \lim_{n\to\infty} \|u_n(t) - u(t)\|_{L^p(\Omega)} = 0 \qquad \text{for all } t \in (0,T].
    \]
In particular,
\[
\|g(u_n)-g(u)\|_{L^p(\Omega)}
=
\|u_n(T)-u(T)\|_{L^p(\Omega)}
\to0,
\]
so trivially assumption $(g1)$ is satisfied.

\noindent For \( u \in C\big([0,T];L^p(\Omega)\big) \) with \( \|u\|_{C([0,T];L^p(\Omega))} := \sup_{t\in[0,T]} \|u(t)\|_{L^p(\Omega)} \leq R \), trivially 
    \[
    \|g(u)\|_{L^p(\Omega)}=\|u(T)\|_{L^p(\Omega)} \leq R,
    \]
    so assumption $(g2)$ is satisfied too.

On the other hand, notice that assumption $(g2_\lambda)$
is not satisfied by the periodic or antiperiodic condition
for any $\lambda>0$. Indeed,
\[
g_\lambda(u)=\pm e^{\lambda T}u(T),
\]
and hence
\[
\sup_{u\in B_R}\|g_\lambda(u)\|_{L^p(\Omega)}
=e^{\lambda T}R>R
\]
for every $R>0$.

\subsubsection{Multipoint condition}
\label{multipoint}
Let $g:C([0,T];L^p(\Omega)) \to L^p(\Omega)$ be defined as 
$$
g(u)(x)=\displaystyle\sum_{i=1}^m c_i z(u(t_i)(x)),
$$
with
\begin{itemize}
\item[$(i_1)$] $\displaystyle\sum_{i=1}^m |c_i| \leq 1$;
\item[$(i_2)$] $z:\mathbb{R} \to \mathbb{R}$ a continuous function such that $|z(v)| \leq |v|$ for every $v \in \mathbb{R}$.
\end{itemize}

\noindent We have by $(i_1)$, $(i_2)$

\[
\begin{aligned}
\|g(u)\|_{L^p(\Omega)}
&\leq\sum_{i=1}^m |c_i|
\|z(u(t_i))\|_{L^p(\Omega)}\\
&\leq\sum_{i=1}^m |c_i|
\|u(t_i)\|_{L^p(\Omega)}\\
&\leq R\sum_{i=1}^m |c_i|
\leq R,
\end{aligned}
\]

for $u\in B_R$ and $r_0 < R < R_0$, which proves
$(g2)$.
Moreover, if we consider $\{u_n\} \subset C([0,T];L^p(\Omega))$ such that $u_n(t) \to u(t)$ for every $t \in (0,T]$, with $u \in C([0,T];L^p(\Omega))$ we have that 

\[
\begin{aligned}
\|g(u_n)-g(u)\|_{L^p(\Omega)}^p
&\leq
\left(
\sum_{i=1}^m |c_i|
\|z(u_n(t_i))-z(u(t_i))\|_{L^p(\Omega)}
\right)^p\\
&\leq
\left(\sum_{i=1}^m |c_i|\right)^{p-1}
\sum_{i=1}^m |c_i|
\|z(u_n(t_i))-z(u(t_i))\|_{L^p(\Omega)}^p\\
&\leq
\sum_{i=1}^m |c_i|
\int_\Omega
|z(u_n(t_i)(x))-z(u(t_i)(x))|^p\,dx.
\end{aligned}
\]
Now, since $t_i>0$, we have
\[
u_n(t_i)\to u(t_i)
\qquad\text{in }L^p(\Omega)
\]
for every $i=1,\ldots,m$.
By $(i_2)$, the Nemytskii operator associated
with $z$ is continuous from $L^p(\Omega)$ into
$L^p(\Omega)$. Indeed, $z$ is continuous and
satisfies the linear growth condition
$|z(v)|\leq |v|$.
Consequently,
\[
z(u_n(t_i))\to z(u(t_i))
\qquad\text{in }L^p(\Omega)
\]
for every $i=1,\ldots,m$, and so
$g(u_n)\to g(u)$ in $L^p(\Omega)$ as well.
Hence, assumption $(g1)$ is satisfied.

In order to verify assumption $(g2_\lambda)$, observe that
\[
g_\lambda(u)(x)
=
\sum_{i=1}^m c_i z(e^{\lambda t_i}u(t_i)(x)).
\]
By $(i_2)$, for every $u\in B_R$, we have
\[
\begin{aligned}
\|g_\lambda(u)\|_{L^p(\Omega)}
&\leq\sum_{i=1}^m |c_i|
\|z(e^{\lambda t_i}u(t_i))\|_{L^p(\Omega)}\\
&\leq\sum_{i=1}^m |c_i|e^{\lambda t_i}
\|u(t_i)\|_{L^p(\Omega)}\\
&\leq R\sum_{i=1}^m |c_i|e^{\lambda t_i}.
\end{aligned}
\]
Therefore, replacing $(i_1)$ with the stronger
assumption
\begin{itemize}
\item[$(i_{1,\lambda})$]
$\displaystyle\sum_{i=1}^m |c_i|e^{\lambda t_i}\leq1$,
\end{itemize}
we obtain
\[
\sup_{u\in B_R}\|g_\lambda(u)\|_{L^p(\Omega)}
\leq R,
\]
and hence $(g2_\lambda)$ is satisfied.
Notice that $(i_{1,\lambda})$ also implies $(i_1)$,
since $e^{\lambda t_i}\geq1$ for every $i=1,\ldots,m$.
In particular, a sufficient condition for
$(i_{1,\lambda})$ is
\[
\sum_{i=1}^m |c_i|\leq e^{-\lambda T}.
\]

\subsubsection{Integral type condition}
\label{subsec:integral}

Let $g:C([0,T];L^p(\Omega)) \to L^p(\Omega)$ be defined as
$$
g(u)(x)=\displaystyle \int_{0}^T \ell(t,x,u(t)(x)) \, dt,
$$
with
\begin{itemize}
\item[$({ii}_1)$] $\ell:[0,T] \times \Omega \times \mathbb{R} \to \mathbb{R}$ a Carath\'eodory function;
\item[$({ii}_2)$] there exists a nonnegative function
$\beta \in L^1([0,T])$ with $\|\beta\|_{L^1([0,T])} \leq 1$ such that 
$$
|\ell(t,x,u)| \leq \beta(t) |u| \quad \mbox{for a.e.} \quad (t,x) \in [0,T] \times \Omega \quad \mbox{and for every} \quad u \in \mathbb{R}.
$$
\end{itemize}
By Minkowski's integral inequality and $(ii_2)$, for every
$u\in B_R$ we have
\begin{align*}
\|g(u)\|_{L^p(\Omega)}
&=
\left(
\int_\Omega
\left|\int_0^T\ell(t,x,u(t)(x))\,dt\right|^pdx
\right)^{1/p}\\
&\leq
\int_0^T
\left(
\int_\Omega|\ell(t,x,u(t)(x))|^pdx
\right)^{1/p}dt\\
&\leq
\int_0^T
\left(
\int_\Omega\beta(t)^p|u(t)(x)|^pdx
\right)^{1/p}dt\\
&=
\int_0^T\beta(t)
\left(\int_\Omega|u(t)(x)|^pdx\right)^{1/p}dt\\
&=
\int_0^T\beta(t)\|u(t)\|_{L^p(\Omega)}\,dt\\
&\leq R\int_0^T\beta(t)\,dt
\leq R.
\end{align*}
Therefore,
\[
\sup_{u\in B_R}\|g(u)\|_{L^p(\Omega)}\leq R
\qquad(r_0<R<R_0),
\]
which proves $(g2)$.

\noindent To verify condition $(g1)$, consider a bounded sequence
$u_n \in C([0,T];L^p(\Omega))$ converging to a function $u\in C([0,T];L^p(\Omega))$ for each $t>0$.
Since $\{u_n\}$ is bounded in
$C([0,T];L^p(\Omega))$ and
$u\in C([0,T];L^p(\Omega))$, there exists $M>0$
such that
\[
\sup_{n\in\mathbb N}
\|u_n\|_{C([0,T];L^p(\Omega))}\leq M,
\qquad
\|u\|_{C([0,T];L^p(\Omega))}\leq M.
\]
Moreover, for a.e. $t\in[0,T]$, by $(ii_1)$
and $(ii_2)$, the Nemytskii operator induced by
$\ell(t,\cdot,\cdot)$ is continuous from
$L^p(\Omega)$ into $L^p(\Omega)$.
Since $u_n(t)\to u(t)$ in $L^p(\Omega)$ for every
$t\in(0,T]$, we deduce that
\[
\ell(t,\cdot,u_n(t)(\cdot))
\to
\ell(t,\cdot,u(t)(\cdot))
\qquad\text{in }L^p(\Omega)
\]
for a.e. $t\in[0,T]$.
Furthermore, by $(ii_2)$,
\begin{align*}
&\|\ell(t,\cdot,u_n(t)(\cdot))
-\ell(t,\cdot,u(t)(\cdot))\|_{L^p(\Omega)}\\
&\qquad\leq
\|\ell(t,\cdot,u_n(t)(\cdot))\|_{L^p(\Omega)}
+
\|\ell(t,\cdot,u(t)(\cdot))\|_{L^p(\Omega)}\\
&\qquad\leq
\beta(t)
\left(
\|u_n(t)\|_{L^p(\Omega)}
+\|u(t)\|_{L^p(\Omega)}
\right)\\
&\qquad\leq 2M\beta(t).
\end{align*}
Thus, by Minkowski's integral inequality, we obtain
\begin{align*}
&\|g(u_n)-g(u)\|_{L^p(\Omega)}\\
&=
\left(
\int_\Omega
\left|
\int_0^T
\left(
\ell(t,x,u_n(t)(x))
-\ell(t,x,u(t)(x))
\right)\,dt
\right|^pdx
\right)^{1/p}\\
&\leq
\int_0^T
\left(
\int_\Omega
\left|
\ell(t,x,u_n(t)(x))
-\ell(t,x,u(t)(x))
\right|^pdx
\right)^{1/p}dt\\
&=
\int_0^T
\|\ell(t,\cdot,u_n(t)(\cdot))
-\ell(t,\cdot,u(t)(\cdot))\|_{L^p(\Omega)}\,dt.
\end{align*}
Since $2M\beta\in L^1(0,T)$, the last term tends
to zero by the dominated convergence theorem.
Consequently,
\[
g(u_n)\to g(u)
\qquad\text{in }L^p(\Omega),
\]
which proves $(g1)$.

Finally, let us investigate under which additional
assumptions condition $(g2_\lambda)$ is satisfied.
Recall that
\[
g_\lambda(u)(x)
=
\int_0^T\ell(t,x,e^{\lambda t}u(t)(x))\,dt.
\]
By $(ii_2)$, we have
\[
|\ell(t,x,e^{\lambda t}u(t)(x))|
\leq\beta(t)e^{\lambda t}|u(t)(x)|.
\]
Therefore, arguing as above, for every $u\in B_R$,
we obtain
\begin{align*}
\|g_\lambda(u)\|_{L^p(\Omega)}
&=
\left(
\int_\Omega
\left|
\int_0^T
\ell(t,x,e^{\lambda t}u(t)(x))\,dt
\right|^pdx
\right)^{1/p}\\
&\leq
\int_0^T
\left(
\int_\Omega
|\ell(t,x,e^{\lambda t}u(t)(x))|^pdx
\right)^{1/p}dt\\
&\leq
\int_0^T
\beta(t)e^{\lambda t}
\|u(t)\|_{L^p(\Omega)}\,dt\\
&\leq
R\int_0^T\beta(t)e^{\lambda t}\,dt.
\end{align*}
Consequently, replacing $(ii_2)$ with the stronger
assumption
\begin{itemize}
\item[$(ii_{2,\lambda})$]
there exists a nonnegative function
$\beta\in L^1(0,T)$ such that
\[
|\ell(t,x,v)|\leq\beta(t)|v|
\]
for a.e. $(t,x)\in[0,T]\times\Omega$ and every
$v\in\mathbb R$, and
\[
\int_0^T e^{\lambda t}\beta(t)\,dt\leq1,
\]
\end{itemize}
we obtain
\[
\sup_{u\in B_R}\|g_\lambda(u)\|_{L^p(\Omega)}
\leq R.
\]
Therefore, under $(ii_{2,\lambda})$, assumption
$(g2_\lambda)$ is satisfied.
Notice that $(ii_{2,\lambda})$ implies $(ii_2)$
and does not require any additional integrability
of $\beta$, since the function $e^{\lambda\cdot}$
is bounded on $[0,T]$.
In particular, a sufficient condition for
$(ii_{2,\lambda})$ is
\[
\|\beta\|_{L^1(0,T)}\leq e^{-\lambda T}.
\]
As a particular example, consider the weighted
mean-value condition
\[
u(0,x)=\int_0^T k(t)u(t,x)\,dt,
\qquad \mbox{for a.e. }x\in\Omega,
\]
where $k\in L^1(0,T)$. In this case, taking
$\ell(t,x,v)=k(t)v$ and $\beta(t)=|k(t)|$,
assumption $(ii_{2,\lambda})$ reduces to
\[
\int_0^T e^{\lambda t}|k(t)|\,dt\leq1.
\]
For instance, taking
\[
k(t)=\frac{\lambda}{e^{\lambda T}-1},
\]
we obtain the nonlocal condition
\[
u(0,x)=
\frac{\lambda}{e^{\lambda T}-1}
\int_0^T u(t,x)\,dt,
\]
which satisfies $(g2_\lambda)$, since
\[
\frac{\lambda}{e^{\lambda T}-1}
\int_0^T e^{\lambda t}\,dt=1.
\]
Notice also that
\[
\frac{\lambda}{e^{\lambda T}-1}
\longrightarrow\frac1T
\qquad\text{as }\lambda\to0^+.
\]
Hence, this condition can be regarded as a modification
of the classical mean-value condition adapted to
the exponential transformation.

\subsubsection{Classical Cauchy initial condition}
Let $g:C([0,T];L^p(\Omega))\to L^p(\Omega)$ be
the constant mapping defined by
\[
g(u)=u_0,
\]
where $u_0\in L^p(\Omega)$ and $\|u_0\|_{L^p(\Omega)}\leq r_0$.
Clearly, $g$ satisfies $(g1)$, $(g2)$ and $(g2_\lambda)$
for every $\lambda>0$.
In particular, by choosing $u_0\neq 0$, the trivial
solution $u\equiv 0$ is excluded.

\subsubsection{Convex combinations of initial conditions}

Let $g_i:C([0,T];L^p(\Omega))\to L^p(\Omega)$,
$i=1,\ldots,m$, be mappings satisfying $(g1)$ and $(g2)$.
Consider the mapping
\[
g(u)=\sum_{i=1}^m\theta_i g_i(u),
\qquad
\theta_i\geq0,\quad \sum_{i=1}^m\theta_i=1.
\]
Clearly, assumption $(g1)$ is preserved under convex
combinations. Moreover, for every $u\in B_R$,
with $r_0<R<R_0$, we have
\[
\|g(u)\|_{L^p(\Omega)}
\leq\sum_{i=1}^m\theta_i\|g_i(u)\|_{L^p(\Omega)}
\leq R\sum_{i=1}^m\theta_i=R,
\]
which proves $(g2)$.
The same argument shows that $(g2_\lambda)$ is preserved
under convex combinations of mappings satisfying
this assumption.

\subsection{Parabolic type differential problems}
\label{Ex}

Combining together the evolution operators, the nonlinear 
forcing terms and the nonlocal initial conditions, 
presented in Subsections \ref{evolution-operator}, 
\ref{nonlinearities}, \ref{nonlocal-condition}, respectively, 
we can prove the existence of at least one mild solution 
to the following parabolic differential equations:

\begin{equation}
\label{eq-polinomial}
\begin{cases}
\displaystyle
\partial_t u(t,x)-\nabla_x\!\cdot\!
\bigl(a(t,x)\,\nabla_x u(t,x)\bigr)+b(t,x)\,u(t,x)
\\
\qquad\qquad
=u(t,x)(1-u(t,x))(u(t,x)-\alpha),
& (t,x)\in(0,T]\times\Omega,\\[2mm]
u(t,x)=0,
& (t,x)\in(0,T]\times\partial\Omega,\\[2mm] 
u(0,x)=u(T,x),
& \text{a.e. }x\in\Omega.
\end{cases}
\end{equation}
or 
\begin{equation}
\label{eq:logistic}
\begin{cases}
\displaystyle
\partial_t u(t,x)-\nabla_x\!\cdot\!
\bigl(a(t,x)\,\nabla_x u(t,x)\bigr)+b(t,x)\,u(t,x)
\\
\displaystyle\qquad\qquad
=-|u(t,x)|^{p-1}u(t,x)
-\frac{u(t,x)}{|x|^{2\eta}+|u(t,x)|^p},
& (t,x)\in(0,T]\times\Omega,\\[3mm]
u(t,x)=0,
& (t,x)\in(0,T]\times\partial\Omega,\\[2mm]
u(0,x)=\displaystyle\sum_{i=1}^m c_i z(u(t_i,x)),
& \text{a.e. }x\in\Omega,
\end{cases}
\end{equation}
where $\Omega \subset \mathbb{R}^{d}$ 
($d=1,2$ or $3$) is a bounded domain 
with boundary of class $C^{1,1}$, 
\( a(t,x) \) and \( b(t,x) \) satisfy the assumptions 
in Subsection \ref{evolution-operator}, 
\(\alpha\in(0,1)\) is a constant and 
$z\in C(\mathbb{R};\mathbb{R})$ satisfies the conditions 
in Subsection \ref{multipoint}.

More precisely, in problem \eqref{eq-polinomial}
we consider the realization of the linear operators
in $X=L^p(\Omega)$ with $p\geq3$ and set
$Y=L^{p/3}(\Omega)$. We further assume that $p>d$,
so that the function
\[
c(h)=Ch^{-d/p}
\]
appearing in $(E2)$ belongs to $L^1(0,T)$.
The nonlinear forcing term satisfies the assumptions
of Theorem \ref{thm:nonlocal}, as shown in Subsection
\ref{nonlinearities}. Moreover, the periodic initial
condition satisfies $(g1)$ and $(g2)$.

As for problem \eqref{eq:logistic}, we assume that
$0\in\Omega$, $1<p<+\infty$ and
\[
\frac{d}{2(p-1)}
\leq\eta<
\frac{dp}{2(p-1)}.
\]
In this case, we set $X=L^p(\Omega)$ and
$Y=L^1(\Omega)$ and require that
\[
d(p-1)<2p,
\]
in order to ensure that the function
\[
c(h)=Ch^{-\frac{d(p-1)}{2p}}
\]
belongs to $L^1(0,T)$.
As shown in Subsection \ref{nonlinearities},
the singular nonlinear forcing term satisfies the
assumptions of Theorem \ref{thm:nonlocal}.
Furthermore, by the results of Subsection
\ref{multipoint}, the multipoint nonlocal condition
satisfies $(g1)$ and $(g2)$, provided that
$(i_1)$ and $(i_2)$ hold.

\noindent Another possible application is 
a parabolic problem involving the non-autonomous
regional fractional Laplacian introduced in
\cite{CreoLancia2024} on a Lipschitz domain 
$\Omega\subset\mathbb{R}^{d}$,
under the assumptions of Subsection
\ref{fractional-Laplacian}:
\begin{equation}
\label{creolancia1}
\begin{cases}
\displaystyle
\partial_t u(t,x)+\mathcal{B}^{s,t}_\Omega u(t,x)
=-\,\bigl|u(t,x)\bigr|^{k-1}\,u(t,x),
& (t,x)\in(0,T]\times\Omega,\\[2mm]
u(0,x)=\displaystyle\int_0^T
\ell(t,x,u(t)(x))\,dt,
& \text{a.e. }x\in\Omega.
\end{cases}
\end{equation}
or
\begin{equation}
\label{creolancia2}
\begin{cases}
\displaystyle
\partial_t u(t,x)+\mathcal{B}^{s,t}_\Omega u(t,x)
=|u(t,x)|^\gamma,
& (t,x)\in(0,T]\times\Omega,\\[2mm]
u(0,x)=\displaystyle\int_0^T
\ell(t,x,u(t)(x))\,dt,
& \text{a.e. }x\in\Omega.
\end{cases}
\end{equation}
where $\mathcal{B}^{s,t}_\Omega$ 
is the operator defined in Subsection
\ref{fractional-Laplacian},
$\ell:[0,T]\times\Omega\times\mathbb{R}\to\mathbb{R}$ 
satisfies the assumptions of Subsection 
\ref{subsec:integral},
and $1<k<2$ in \eqref{creolancia1},
while in \eqref{creolancia2} $0<\gamma<1$.

As for problem \eqref{creolancia1}, we set
$X=L^2(\Omega)$ and $Y=L^{2/k}(\Omega)$.
Under the assumptions of Subsection
\ref{fractional-Laplacian} ensuring properties
$(E1)$ and $(E2)$ for these spaces, all the
assumptions of Theorem \ref{thm:nonlocal} are
satisfied, provided that $\ell$ satisfies
$(ii_1)$ and $(ii_2)$ in Subsection
\ref{subsec:integral}.

As for problem \eqref{creolancia2}, we set
$X=Y=L^2(\Omega)$ and apply Corollary \ref{ex-cor}.
Indeed, as shown in Subsection \ref{nonlinearities},
the transformed nonlinearity
\[
\widehat f(t,u)
=e^{-\lambda t}f(t,e^{\lambda t}u)-\lambda u
=e^{-(1-\gamma)\lambda t}|u|^\gamma-\lambda u
\]
satisfies the required dissipativity condition
for a suitable choice of the parameters $\lambda$
and $r_0$.

Consequently, in this case, we require that the
nonlocal initial condition satisfies $(g2_\lambda)$
instead of $(g2)$. To this aim, we assume that
$\ell$ satisfies $(ii_1)$ and $(ii_{2,\lambda})$
in Subsection \ref{subsec:integral}, where $\lambda$
is the same parameter appearing in the definition
of $\widehat f$. In particular, we require that
\[
\int_0^T e^{\lambda t}\beta(t)\,dt\leq1.
\]
Under these assumptions, the existence of at least
one mild solution to \eqref{creolancia2} follows
from Corollary \ref{ex-cor}.

\noindent
Clearly, the nonlinear forcing terms appearing
in \eqref{creolancia1} and \eqref{creolancia2}
can also be combined with the classical
non-autonomous elliptic operators in $L^2(\Omega)$
introduced in Subsection \ref{evolution-operator}.
In particular, we can consider the following
parabolic problem:
\begin{equation}
\label{eq:classical-power}
\begin{cases}
\displaystyle
\partial_t u(t,x)-\nabla_x\!\cdot\!
\bigl(a(t,x)\nabla_x u(t,x)\bigr)+b(t,x)u(t,x)
\\
\qquad\qquad
=-|u(t,x)|^{k-1}u(t,x),
& (t,x)\in(0,T]\times\Omega,\\[2mm]
u(t,x)=0,
& (t,x)\in(0,T]\times\partial\Omega,\\[2mm]
u(0,x)=\displaystyle\int_0^T
\ell(t,x,u(t,x))\,dt,
& \text{a.e. }x\in\Omega,
\end{cases}
\end{equation}
where $1<k<2$, $X=L^2(\Omega)$ and
$Y=L^{2/k}(\Omega)$.
The existence of at least one mild solution
follows from Theorem \ref{thm:nonlocal},
provided that the corresponding assumptions
of Subsections \ref{evolution-operator},
\ref{nonlinearities} and \ref{subsec:integral}
are satisfied.

Analogously, replacing the nonlinear forcing term
in \eqref{eq:classical-power} with $|u|^\gamma$,
$0<\gamma<1$, and setting $X=Y=L^2(\Omega)$,
we can apply Corollary \ref{ex-cor}, provided
that the nonlocal initial condition satisfies
$(g1)$ and $(g2_\lambda)$.

\noindent
Moreover, choosing $p=2$, the singular
nonlinearity appearing in \eqref{eq:logistic}
can also be combined with either the classical
or the regional fractional Laplacian in
$L^2(\Omega)$. In this case, the nonlinear
forcing term reads
\[
f(t,u)(x)=-|u(x)|u(x)
-\frac{u(x)}{|x|^{2\eta}+|u(x)|^2},
\qquad
\frac{d}{2}\leq\eta<d,
\]
and we set $X=L^2(\Omega)$ and $Y=L^1(\Omega)$.
For the classical elliptic operators we require
$d<4$, whereas for the regional fractional
Laplacian we require that the associated
evolution family satisfies $(E1)$ and $(E2)$
also for $Y=L^1(\Omega)$.
In both cases, the existence result follows
from Theorem \ref{thm:nonlocal}.

\noindent
We also point out that the nonlocal initial
conditions appearing in the above problems can be
interchanged, provided that the corresponding
assumptions of Subsection \ref{nonlocal-condition}
are satisfied.

More precisely, when applying Theorem
\ref{thm:nonlocal}, we can consider any of the
periodic, antiperiodic, multipoint or integral
type conditions satisfying $(g1)$ and $(g2)$.
On the other hand, when applying Corollary
\ref{ex-cor}, we can consider the multipoint
and integral type conditions satisfying
$(i_{1,\lambda})$, $(i_2)$ and $(ii_1)$,
$(ii_{2,\lambda})$, respectively.
As observed in Subsection \ref{nonlocal-condition},
the periodic and antiperiodic conditions cannot
be directly considered in this latter case,
since they do not satisfy $(g2_\lambda)$
for $\lambda>0$.

\noindent With the substitutions described in 
Subsections \ref{evolution-operator}, 
\ref{nonlinearities} and \ref{nonlocal-condition}, 
it is possible to write each one of the above 
partial differential equations as the ordinary 
differential equation \eqref{main-prob} in the infinite 
dimensional space $X=L^p(\Omega)$, $1<p<+\infty$.
Moreover, in the cited subsections we have proven 
that the corresponding family of linear operators 
$\{A(t)\}$, nonlinearities 
$f:[0,T]\times L^p(\Omega)\to L^q(\Omega)$,
$1\leq q\leq p<+\infty$, and nonlocal initial 
conditions 
$g:C([0,T];L^p(\Omega))\to L^p(\Omega)$
satisfy, for the above choices of $p$ and $q$,
the assumptions required by Theorem \ref{thm:nonlocal}
or Corollary \ref{ex-cor}, namely $(E1)$, $(E2)$,
$(f1)$, $(f2)$, $(f3)$, $(f4)$ or $(f4')$,
and $(g1)$ together with $(g2)$ or $(g2_\lambda)$,
respectively.
So, we get the existence of at least one mild solution 
for each one of the above differential problems 
applying Theorem \ref{thm:nonlocal} or Corollary 
\ref{ex-cor}.

\section*{Conclusions}
The core of our approach combines several advanced tools from the theory of evolution equations.
Maximal \( p \)-regularity provides a robust analytic framework for treating non-autonomous operators and their associated evolution families,
while compactness properties ensure the applicability of topological fixed point arguments.
The Leray--Schauder continuation principle was then employed to guarantee the existence of solutions.

\noindent A key technical ingredient is the use of energy-type inequalities derived from duality mappings in uniformly smooth Banach spaces.

\noindent The abstract theorem has been illustrated by several applications to semilinear parabolic type equations with superlinear nonlinearities and various initial conditions
(see Section \ref{ex:nonlocal-superlinear}).
This demonstrates the flexibility and effectiveness of the framework in treating concrete problems with nonlocal features and superlinear growth.

\vspace{.5cm}
\begin{center}
  {\bf Acknowledgments}  
\end{center}

\noindent The authors are members of the research group GNAMPA (INDAM).
\noindent The author V. Colao acknowledges the support of the
GNAMPA--INdAM 2026 project ``Nuovi aspetti teorici
e computazionali per le EDO'' (CUP E53C25002010001)
and his research affiliation with the Institute for
High Performance Computing and Networking of the
National Research Council of Italy (ICAR-CNR).

\end{document}